\documentclass[reqno,12pt,twoside]{article}
\usepackage{fullpage}
\usepackage{lmodern}
\usepackage{amssymb}
\usepackage{amsmath}
\usepackage{amsthm}
\IfFileExists{needspace.sty}{%
  \usepackage{needspace}
}{%
  \newcommand{\Needspace}[1]{%
    \par\begingroup
    \dimen0=#1\relax
    \dimen2=\pagegoal\relax
    \advance\dimen2 by -\pagetotal
    \ifdim\dimen0>\dimen2\newpage\fi
    \endgroup
  }
}
\newtheorem{theorem}{Theorem}

\newtheorem{lemma}{Lemma}

\newcommand{\N}{\mathbb N}
\newcommand{\Erdos}{Erd\H{o}s}
\newtheorem*{enproblem}{\Erdos--Nathanson Problem}
\allowdisplaybreaks[2]
\usepackage[hidelinks]{hyperref}
\hypersetup{
  pdftitle={A minimal asymptotic basis of order four consisting of squares},
  pdfauthor={Shi-Qiang Chen},
  pdfsubject={Sums of four squares and minimal asymptotic bases}
}

\begin{document}

\title{\Large A minimal asymptotic basis of order four consisting of squares
}\author{\large Shi-Qiang Chen\thanks{This work is supported by the National Natural Science Foundation of China (Grant No.
12301003), the Anhui Provincial Natural Science Foundation (Grant No. 2308085QA02) and
the University Natural Science Research Project of Anhui Province (Grant No. 2022AH050171).}}
\date{} \maketitle
 \vskip -3cm
\begin{center}
\vskip -1cm { \small
\begin{center}
 School of Mathematics and Statistics, Anhui Normal
University
\end{center}
\begin{center}
Wuhu 241002, PR China
\end{center}}
\end{center}

{\bf Abstract.}  Let $A$ be a set of nonnegative integers. We call $A$ an
asymptotic basis of order $4$ if every sufficiently large integer can be
expressed as the sum of four elements in $A$. An asymptotic basis $A$ of
order $4$ is minimal if the set $A\setminus\{a\}$ is no longer an asymptotic
basis of order $4$ for every $a\in A$. Let $S$ be the set of all squares.
 Lagrange's four-square theorem shows that $S$ is an asymptotic basis of
order $4$. In this paper, we prove that there exists a subset $A$ of $S$
which is a minimal asymptotic basis of order $4$. This gives an affirmative
answer to a problem posed by \Erdos\ and Nathanson in 1980.



\section{Introduction}

Let $\N$ be the set of all nonnegative integers, and let $\mathbb Z$ be the set of all integers. For $A\subseteq\N$ and a positive integer $h$, let
\[
  hA=\{a_1+\cdots+a_h:a_1,\ldots,a_h\in A\}.
\]
We call $A$ an asymptotic basis of order $h$ if every sufficiently large
integer can be expressed as the sum of $h$ elements in $A$. An asymptotic basis $A$ of order $h$ is minimal if $A\setminus\{a\}$
is no longer an asymptotic basis of order $h$ for every $a\in A$.

In 1955, St\"ohr \cite{Stohr1955} introduced the concept of minimality.
In 1956, H\"artter \cite{Hartter1956} gave a nonconstructive proof of the
existence of minimal asymptotic bases. In 1974, Nathanson
\cite{Nathanson1974} constructed explicit examples. Nathanson
\cite{Nathanson1974} also constructed
an asymptotic basis of order $2$ which contains no minimal asymptotic
basis of order $2$. Thus, an asymptotic basis need not contain a minimal
asymptotic basis of the same order. In 1979, \Erdos\ and Nathanson \cite{EN1979} obtained sufficient
conditions for an asymptotic basis of order $2$ to contain a minimal
asymptotic basis of order $2$. In 1995, \Erdos, Nathanson and Tetali
\cite{ENT1995} extended such criteria to higher orders. 

The squares give a classical example of an asymptotic basis. Let $S=\{t^2:t\in\N\}$. In 1770, Lagrange \cite{Lagrange1770} proved that every nonnegative integer can be expressed as the sum of four squares
of nonnegative integers. Lagrange's theorem shows that $S$ is an asymptotic basis of order $4$.
It is natural to ask whether $S$ contains a minimal asymptotic basis
of the same order. In 1980, \Erdos\ and Nathanson
\cite{EN1980} asked the following problem.

\begin{enproblem}
Does there exist a subset $A$ of $S$ which is a minimal asymptotic basis of
order $4$?
\end{enproblem}

For further results on representation numbers and thin sets of squares,
see \cite{CEN1980,EN1981,Grosswald,Jacobi1829,Spencer1996,Wirsing1986,Zollner1985}.
For results on sums of four squares with prime or almost prime variables,
see \cite{BF1994,HT2003,TZ2017,Wooley2002}.
Thin asymptotic bases consisting of higher powers have also been studied
in Waring's problem; see \cite{Vu2000,Wooley2003}.

In this paper, we give an affirmative answer to the above problem.
Indeed, we prove the following result.

\begin{theorem}\label{thm1}
There exists a subset $A$ of $S$ which is a minimal asymptotic basis of
order $4$.
\end{theorem}

\section{Lemmas}

\begin{lemma}\label{lem1}
Let $c,d$ be fixed positive integers. For any $\varepsilon>0$ and integer $N\geq1$, we have
\begin{equation*}
\bigl|\{(x,y)\in\mathbb Z^2:cx^2+dy^2=N\}\bigr|
\ll_{c,d,\varepsilon}N^\varepsilon.
\end{equation*}
Let $d\in\{2,3\}$ and let $K>0$ be fixed. For any $\varepsilon>0$,
$X\geq2$ and integer $v$ with $0<|v|\leq KX$, we have
\begin{equation}\label{eq1}
\bigl|\{(x,y)\in\mathbb Z^2:
 |x|,|y|\leq K\sqrt X,\ y^2-dx^2=v\}\bigr|
\ll_{d,K,\varepsilon}X^\varepsilon.
\end{equation}
\end{lemma}

\begin{proof}
Let
\[
\tau(M)=\sum_{a\mid M}1,\qquad
\rho_q(M)=\bigl|\{r\pmod M:r^2\equiv q\pmod M\}\bigr|
\quad(M\geq1,\ q\ne0),
\]
where $\rho_q(1)=1$.

First, let $\theta>0$ and put $P=2^{1/\theta}$. For every positive integer $e$, we have
\begin{align*}
e+1&\leq2^e\leq p^{e\theta}
&& (p>P),\\
(e+1)p^{-e\theta}
&\leq\sum_{j\geq0}(j+1)p^{-j\theta}
=(1-p^{-\theta})^{-2}
&& (p\leq P).
\end{align*}
Thus, for $M=\prod_pp^{e_p}$, we have
\begin{equation}\label{eq2}
\tau(M)=\prod_p(e_p+1)
\leq\prod_{p\leq P}(1-p^{-\theta})^{-2}\prod_pp^{e_p\theta}
\ll_\theta M^\theta.
\end{equation}

We next estimate the number of roots of a quadratic congruence. Suppose that $p\nmid q$, and fix a root $r_0$.
For any other root $r$, we have
\[
p^e\mid(r-r_0)(r+r_0),\qquad p\nmid rr_0.
\]
If $p$ is an odd prime, then
\[
p\nmid\gcd(r-r_0,r+r_0),\qquad
r\equiv r_0\ \text{or}\ -r_0\pmod{p^e},
\qquad \rho_q(p^e)\leq2.
\]
If $p=2$ and $e\geq2$, then
\[
\min\{v_2(r-r_0),v_2(r+r_0)\}=1,\qquad
r\equiv r_0\ \text{or}\ -r_0\pmod{2^{e-1}},
\qquad \rho_q(2^e)\leq4.
\]
For $e=1$, we also have $\rho_q(2)\leq2\leq4$.

In general, write $\delta=v_p(|q|)$. If $e\leq\delta$, then
\[
\rho_q(p^e)
=\bigl|\{r\pmod{p^e}:p^{\lceil e/2\rceil}\mid r\}\bigr|
=p^{\lfloor e/2\rfloor}.
\]
If $e>\delta$ and $r^2\equiv q\pmod{p^e}$, then
\[
v_p(r^2-q)\geq e>\delta.
\]
If $2v_p(r)\ne\delta$, then
\[
e\leq v_p(r^2-q)=\min\{2v_p(r),\delta\}\leq\delta<e.
\]
Hence
\[
 2v_p(r)=\delta.
\]
It follows that
\[
\rho_q(p^e)=0
\quad(e>\delta,\ \delta\ \text{is odd}).
\]
If $e>\delta=2a$, write $r=p^au$. Then
\begin{align*}
r^2\equiv q\pmod{p^e},
\qquad&
u^2\equiv q/p^{2a}\pmod{p^{e-2a}},\qquad p\nmid u,\\
\rho_q(p^e)
&=p^a\rho_{q/p^{2a}}(p^{e-2a}).
\end{align*}
Combining the above estimates, we obtain
\[
\rho_q(p^e)\leq
\begin{cases}
2p^{\lfloor v_p(|q|)/2\rfloor},&p\ne2,\\
4p^{\lfloor v_p(|q|)/2\rfloor},&p=2.
\end{cases}
\]
By the Chinese remainder theorem, we have
\begin{align}
\rho_q(M)
&=\prod_{p^e\parallel M}\rho_q(p^e)\nonumber\\
&\leq
2^{\omega(M)+1}
\prod_{p\mid M}p^{\lfloor v_p(|q|)/2\rfloor}
\leq2\sqrt{|q|}\,\tau(M),                         \label{eq3}
\end{align}
where $\omega(M)$ is the number of distinct prime divisors of $M$, and $\omega(1)=0$.

Let $D$ be a positive integer and put
\[
P_D(M)=
\bigl|\{(u,w)\in\mathbb Z^2:
 \gcd(u,w)=1,\ u^2+Dw^2=M\}\bigr|.
\]
If $M=1$, then $P_D(1)\leq4=4\rho_{-D}(1)$.
Now suppose that $M\geq2$. For every pair $(u,w)$ counted above, we have
\[
\gcd(w,M)=\gcd(w,u^2)=1,\qquad
r\equiv uw^{-1}\pmod M,\qquad r^2\equiv-D\pmod M.
\]
Fix $r$ and a corresponding solution $(u_0,w_0)$. For any other solution corresponding to the same $r$, let
\[
s=uu_0+Dww_0,\qquad t=uw_0-u_0w.
\]
Then
\begin{align*}
t&\equiv rw w_0-rw_0w=0\pmod M,\\
s^2+Dt^2
&=(u^2+Dw^2)(u_0^2+Dw_0^2)=M^2.                 
\end{align*}
Writing $t=kM$, we obtain
\[
k\in\mathbb Z,\qquad
Dk^2\leq1,\qquad s^2=M^2(1-Dk^2).
\]
It follows that
\[
(s,k)\in
\begin{cases}
\{(M,0),(-M,0),(0,1),(0,-1)\},&D=1,\\
\{(M,0),(-M,0)\},&D\geq2.
\end{cases}
\]
Moreover,
\[
u=\frac{u_0s+Dw_0t}{M},\qquad
w=\frac{w_0s-u_0t}{M}.
\]
By \eqref{eq3}, we have
\begin{equation*}
P_D(M)\leq4\rho_{-D}(M)\leq8\sqrt D\,\tau(M).
\end{equation*}
For an arbitrary solution, let $g=\gcd(u,w)$. Then
\[
g^2\mid M,\qquad
(u/g)^2+D(w/g)^2=M/g^2,\qquad
\gcd(u/g,w/g)=1.
\]
Thus
\begin{align*}
\bigl|\{(u,w)\in\mathbb Z^2:u^2+Dw^2=M\}\bigr|
&=\sum_{g^2\mid M}P_D(M/g^2)\\
&\leq8\sqrt D\sum_{g^2\mid M}\tau(M/g^2)
\leq8\sqrt D\,\tau(M)^2.                         
\end{align*}
Taking $D=cd$ and $M=cN$, by \eqref{eq2}, we obtain
\begin{align*}
\bigl|\{(x,y)\in\mathbb Z^2:cx^2+dy^2=N\}\bigr|
&=\bigl|\{(u,w)\in\mathbb Z^2:
 u^2+cdw^2=cN,\ c\mid u\}\bigr|\\
&\leq8\sqrt{cd}\,\tau(cN)^2
\ll_{c,d,\varepsilon}N^\varepsilon.
\end{align*}
This proves the first estimate. Moreover,
\[
\bigl|\{(x,y)\in\mathbb Z^2:cx^2+dy^2=N\}\bigr|
=\begin{cases}1,&N=0,\\0,&N<0.\end{cases}
\]

We now prove \eqref{eq1}. Let
\[
(a_2,b_2)=(3,2),\qquad(a_3,b_3)=(2,1),\qquad
\varepsilon_d=a_d+b_d\sqrt d.
\]
Then
\begin{equation*}
a_d^2-db_d^2=1,\qquad
\varepsilon_d^{-1}=a_d-b_d\sqrt d,\qquad
\varepsilon_d^j\in\mathbb Z+\mathbb Z\sqrt d
\quad(j\in\mathbb Z).
\end{equation*}
Let $A,B\in\mathbb Z$ satisfy $A^2-dB^2=1$. First, suppose that
$\zeta=A+B\sqrt d>0$, and put
\[
j=\left\lfloor\frac{\log\zeta}{\log\varepsilon_d}\right\rfloor,
\qquad
\beta=\zeta\varepsilon_d^{-j}=U+V\sqrt d.
\]
Then
\begin{align*}
U,V&\in\mathbb Z,\qquad U^2-dV^2=1,\qquad
1\leq\beta<\varepsilon_d,\\
U&=\frac{\beta+\beta^{-1}}2,\qquad
V=\frac{\beta-\beta^{-1}}{2\sqrt d},\qquad 1\leq U<a_d,\qquad V\geq0.
\end{align*}
Moreover,
\begin{align*}
\{(U,V)\in\mathbb Z^2:
 1\leq U<3,\ V\geq0,\ U^2-2V^2=1\}
&=\{(1,0)\},\\
\{(U,V)\in\mathbb Z^2:
 1\leq U<2,\ V\geq0,\ U^2-3V^2=1\}
&=\{(1,0)\}.
\end{align*}
Hence $\beta=1$ and $\zeta=\varepsilon_d^j$. If $\zeta<0$, applying the same argument to $-\zeta$, we obtain
\begin{equation}\label{eq4}
\{A+B\sqrt d:A,B\in\mathbb Z,\ A^2-dB^2=1\}
=\{\pm\varepsilon_d^j:j\in\mathbb Z\}.
\end{equation}

Write $q=|v|$. For any solution counted in \eqref{eq1}, let
\[
g=\gcd(x,y),\qquad
x=gu,\quad y=gw,\quad
m=v/g^2,\quad M=|m|=q/g^2.
\]
Then
\begin{equation}\label{eq5}
g^2\mid q,\quad
\gcd(u,w)=1,\quad w^2-du^2=m,\quad
|u|,|w|\leq K\sqrt X/g.
\end{equation}
Since
\[
\gcd(u,M)=\gcd(u,w^2)=1
\]
there exists a unique residue class $r\pmod M$ such that
\[
w\equiv ru\pmod M,\qquad r^2\equiv d\pmod M.
\]
If $M=1$, take $r=0$.

Fix $g,r$ for which a solution exists, and choose a corresponding
solution $(u_0,w_0)$ satisfying \eqref{eq5}.
For any solution $(u,w)$ corresponding to the same $g,r$, we have
\begin{align*}
ww_0-duu_0&\equiv(r^2-d)uu_0=0\pmod M,\\
uw_0-wu_0&\equiv ruu_0-ruu_0=0\pmod M.
\end{align*}
Thus
\begin{equation*}
\frac{w+u\sqrt d}{w_0+u_0\sqrt d}
=\frac{ww_0-duu_0}{m}
 +\frac{uw_0-wu_0}{m}\sqrt d
=A+B\sqrt d,
\qquad A,B\in\mathbb Z.
\end{equation*}
Moreover,
\[
A^2-dB^2
=\frac{(w^2-du^2)(w_0^2-du_0^2)}{m^2}=1.
\]
By \eqref{eq4}, we have
\begin{equation}\label{eq6}
w+u\sqrt d
=\pm(w_0+u_0\sqrt d)\varepsilon_d^j,\qquad j\in\mathbb Z.
\end{equation}

Let $C=2+K(1+\sqrt d)$ and write $\alpha=w+u\sqrt d$. By \eqref{eq5}, we have
\begin{align*}
|\alpha|,\ |w-u\sqrt d|
&\leq C\sqrt X/g,\\
|\alpha|\ |w-u\sqrt d|
&=q/g^2.
\end{align*}
It follows that
\begin{equation*}
\frac{q}{Cg\sqrt X}\leq|\alpha|\leq\frac{C\sqrt X}{g}.
\end{equation*}
Let $\alpha_0=w_0+u_0\sqrt d$. Combining this with \eqref{eq6}, we obtain
\[
\frac{\log(q/(Cg\sqrt X|\alpha_0|))}{\log\varepsilon_d}
\leq j\leq
\frac{\log(C\sqrt X/(g|\alpha_0|))}{\log\varepsilon_d}.
\]
Hence the number of solutions corresponding to the same $g,r$ is at most
\begin{equation*}
2+\frac{2\log(C^2X/q)}{\log\varepsilon_d}
\leq2+\frac{2\log(C^2X)}{\log\varepsilon_d}
\ll_{d,K}\log X.
\end{equation*}
By \eqref{eq3}, \eqref{eq2} and $q\leq KX$, we have
\begin{align*}
&\bigl|\{(x,y)\in\mathbb Z^2:
 |x|,|y|\leq K\sqrt X,\ y^2-dx^2=v\}\bigr|\\
&\qquad\ll_{d,K}\log X\sum_{g^2\mid q}\rho_d(q/g^2)\\
&\qquad\ll_{d,K}\log X\sum_{g^2\mid q}\tau(q/g^2)\\
&\qquad\ll_{d,K}\tau(q)^2\log X\\
&\qquad\ll_{d,K,\varepsilon}
q^{\varepsilon/2}X^{\varepsilon/2}
\ll_{d,K,\varepsilon}X^\varepsilon.
\end{align*}
This proves \eqref{eq1} and completes the proof of Lemma \ref{lem1}.
\end{proof}

Let $O$ be the set of odd squares, that is,
\[
O=\{(2t+1)^2:t\in\N\}.
\]

For every $b\in O$, let
\begin{equation*}
 \ell_b=\min\{b,\lceil b^{2/3}\log(3b)\rceil\},
 \qquad p_b=\frac{\ell_b}{b}.
\end{equation*}
If $g_b=\min\{1,b^{-1/3}\log(3b)\}$, then
\[
 g_b\leq p_b\leq g_b+b^{-1}\leq2g_b,\qquad 0<p_b\leq1.
\]
Thus, for every $\varepsilon>0$, we have
\begin{equation}\label{eq7}
 p_b\ll_\varepsilon b^{-1/3+\varepsilon},\qquad
 p_{x^2}\ll_\varepsilon x^{-2/3+\varepsilon}
 \quad(x\geq1,\ x\ \text{is odd}).
\end{equation}
For a finite set $H\subseteq O$ and $T\subseteq H$, let
\begin{equation*}
 w_H(T)=\prod_{b\in T}p_b\prod_{b\in H\setminus T}(1-p_b).
\end{equation*}
These weights can also be expressed by counting finite arrays of integers. Let
\[
 \mathcal A_H=\prod_{b\in H}\{1,\ldots,b\},\qquad
 T(z)=\{b\in H:z_b\leq\ell_b\}
 \quad(z=(z_b)_{b\in H}\in\mathcal A_H).
\]
Then
 \[|\mathcal A_H|=\prod_{b\in H}b,\]
 \[|\{z\in\mathcal A_H:T(z)=T\}|=\prod_{b\in T}\ell_b\prod_{b\in H\setminus T}(b-\ell_b),\]
 \[w_H(T)=\frac{|\{z\in\mathcal A_H:T(z)=T\}|}{|\mathcal A_H|},
 \qquad\sum_{T\subseteq H}w_H(T)=1.\]

For a condition $\Phi$ depending only on which elements of $H$ belong to $T$, let
\[
 \mathcal W_H(\Phi)=
 \sum_{\substack{T\subseteq H\\\Phi(T)\ \text{holds}}}w_H(T).
\]
If $H\subseteq H'$, then
\begin{align}
 \sum_{\substack{T'\subseteq H'\\T'\cap H=T}}w_{H'}(T')
 &=w_H(T)\prod_{b\in H'\setminus H}\{p_b+(1-p_b)\}
 =w_H(T),\notag\\
 \mathcal W_{H'}(\Phi)&=\mathcal W_H(\Phi).\label{eq8}
\end{align}
We shall write $\mathcal W(\Phi)$ for this common value. For finitely many conditions, we have
\begin{equation}\label{eq9}
 \mathcal W(\Phi_1\ \text{or}\cdots\text{or}\ \Phi_s)
 \leq\sum_{i=1}^s\mathcal W(\Phi_i).
\end{equation}
Moreover, for $U\subseteq H$, we have
\begin{equation}\label{eq10}
 \mathcal W(U\subseteq T)
 =\sum_{U\subseteq T\subseteq H}w_H(T)
 =\prod_{b\in U}p_b.
\end{equation}

\begin{lemma}\label{lem2}
Let $\mathcal F$ be a finite family, and let each $F\in\mathcal F$ correspond to a nonempty finite set
$V(F)\subseteq O$. For $T\subseteq O$, let
\begin{align*}
 \mathcal F(T)&=\{F\in\mathcal F:V(F)\subseteq T\},\\
 \nu_T(\mathcal F)
 &=\max\bigl\{|\mathcal G|:\mathcal G\subseteq\mathcal F(T),\
       V(F)\cap V(G)=\varnothing\
       (F\ne G,\ F,G\in\mathcal G)\bigr\},\\
 \lambda&=\sum_{F\in\mathcal F}\prod_{b\in V(F)}p_b.
\end{align*}
For every positive integer $k$, we have
\begin{equation*}
 \mathcal W\bigl(\nu_T(\mathcal F)\geq k\bigr)
 \leq\frac{\lambda^k}{k!}.
\end{equation*}
If $|V(F)|\leq h$ and
\[
 |\{F\in\mathcal F(T):b\in V(F)\}|\leq g
 \qquad(b\in O),
\]
then
\begin{equation*}
 |\mathcal F(T)|\leq hg\,\nu_T(\mathcal F).
\end{equation*}
\end{lemma}
\begin{proof}
For $F_1,\ldots,F_k\in\mathcal F$ such that
$V(F_1),\ldots,V(F_k)$ are pairwise disjoint, by
\eqref{eq10}, we have
\[
 \mathcal W\left(\bigcup_{i=1}^kV(F_i)\subseteq T\right)
 =\prod_{b\in\bigcup_{i=1}^kV(F_i)}p_b
 =\prod_{i=1}^k\prod_{b\in V(F_i)}p_b.
\]
Thus
\begin{align*}
 \mathcal W\bigl(\nu_T(\mathcal F)\geq k\bigr)
 &\leq\frac1{k!}
  \sum_{\substack{F_1,\ldots,F_k\in\mathcal F\\
       V(F_i)\cap V(F_j)=\varnothing\ (i\ne j)}}
       \prod_{i=1}^k\prod_{b\in V(F_i)}p_b\\
 &\leq\frac1{k!}
    \prod_{i=1}^k
       \left(\sum_{F_i\in\mathcal F}
                \prod_{b\in V(F_i)}p_b\right)
 =\frac{\lambda^k}{k!}.
\end{align*}
Take $\mathcal G=\{F_1,\ldots,F_s\}\subseteq\mathcal F(T)$ such that
\[
 s=\nu_T(\mathcal F),\qquad
 V(F_i)\cap V(F_j)=\varnothing\quad(i\ne j).
\]
Then
\[\mathcal F(T)\subseteq\bigcup_{i=1}^s\ \bigcup_{b\in V(F_i)}\{F\in\mathcal F(T):b\in V(F)\},\]
and so
\[|\mathcal F(T)|\leq\sum_{i=1}^s\sum_{b\in V(F_i)}|\{F\in\mathcal F(T):b\in V(F)\}|\leq shg=hg\,\nu_T(\mathcal F).\]
\end{proof}

\begin{lemma}\label{lem3}
Let $V$ be a finite set, and let $0\leq p_v\leq1$ for $v\in V$. For
$A\subseteq V$, let
\[
 w(A)=\prod_{v\in A}p_v\prod_{v\in V\setminus A}(1-p_v),
 \qquad
 L(f)=\sum_{A\subseteq V}w(A)f(A).
\]
The empty product is defined to be $1$. Let $f,g$ be real-valued functions on the subsets of $V$ such that
whenever $A\subseteq B\subseteq V$, we have
\[
 f(A)\leq f(B),\qquad g(A)\geq g(B).
\]
Then
\begin{equation*}
 L(fg)\leq L(f)L(g).
\end{equation*}
\end{lemma}
\begin{proof}
First, we have
\begin{equation}\label{eq11}
 \sum_{A\subseteq V}w(A)
 =\prod_{v\in V}\{p_v+(1-p_v)\}=1.
\end{equation}
We proceed by induction on $|V|$. If $V=\varnothing$, then equality holds.
Suppose that the result holds for sets with fewer than $|V|$ elements. Take $v\in V$ and put
$V'=V\setminus\{v\}$ and $p=p_v$. For $A\subseteq V'$, let
\[
 w'(A)=\prod_{u\in A}p_u\prod_{u\in V'\setminus A}(1-p_u),
\]
\[
 f_0(A)=f(A),\quad f_1(A)=f(A\cup\{v\}),\qquad
 g_0(A)=g(A),\quad g_1(A)=g(A\cup\{v\}).
\]
Let
\[
 F_i=\sum_{A\subseteq V'}w'(A)f_i(A),\qquad
 G_i=\sum_{A\subseteq V'}w'(A)g_i(A)\qquad(i=0,1).
\]
By the assumptions and $w'(A)\geq0$, we have
\[
 F_0\leq F_1,\qquad G_0\geq G_1.
\]
For $i=0,1$, by the induction hypothesis, we have
\[
 \sum_{A\subseteq V'}w'(A)f_i(A)g_i(A)\leq F_iG_i.
\]
Thus
\begin{align*}
 L(fg)
 &\leq(1-p)F_0G_0+pF_1G_1\\
 &=\{(1-p)F_0+pF_1\}\{(1-p)G_0+pG_1\}\\
 &\qquad+p(1-p)(F_1-F_0)(G_1-G_0)\\
 &\leq\{(1-p)F_0+pF_1\}\{(1-p)G_0+pG_1\}\\
 &=L(f)L(g).
\end{align*}
This completes the induction.
\end{proof}

For the same finite set $V$, let two sets of parameters satisfy $0\leq q_v\leq p_v\leq1$,
and write $L_{\mathbf q}$ and $L_{\mathbf p}$ for the corresponding weighted sums, respectively.
If $f$ is nonincreasing with respect to set inclusion, then
\begin{equation}\label{eq12}
 L_{\mathbf p}(f)\leq L_{\mathbf q}(f).
\end{equation}
Indeed, when only the parameter at $v$ is changed from $q_v$ to $p_v$, the new weighted sum minus the old one is
\[
 (p_v-q_v)\sum_{A\subseteq V\setminus\{v\}}w'(A)
       \{f(A\cup\{v\})-f(A)\}\leq0.
\]
Changing the parameters at the elements of $V$ one at a time, we obtain \eqref{eq12}.

\begin{lemma}\label{lem4}
We use the notation of Lemma \ref{lem3}. Let
$\mathcal F=\{F_1,\ldots,F_M\}$ be a family of distinct nonempty subsets of $V$, and put
\[
 X(A)=|\{i:1\leq i\leq M,\ F_i\subseteq A\}|,
\]
\[
 \mu_i=\prod_{v\in F_i}p_v,\qquad
 \mu_{ij}=\prod_{v\in F_i\cup F_j}p_v,\qquad
 \mu=\sum_{i=1}^M\mu_i,
\]
\[
 \Delta=\sum_{\substack{1\leq i,j\leq M\\i\ne j,\ F_i\cap F_j\ne\varnothing}}
                  \mu_{ij}.
\]
Here the sum defining $\Delta$ is taken over ordered pairs $(i,j)$. Then, for $0\leq t<1$, we have
\begin{equation}\label{eq13}
 \sum_{A\subseteq V}w(A)(1-t)^{X(A)}
 \leq\exp\left(-t\mu+\frac{t^2\Delta}{2}\right).
\end{equation}
In particular, if $\mu>0$, then
\begin{equation*}
 \sum_{\substack{A\subseteq V\\X(A)\leq\mu/2}}w(A)
 \leq\exp\left(-\frac{\mu^2}{8(\mu+\Delta)}\right).
\end{equation*}
If $\mu=0$, then the last sum is at most $1$.
\end{lemma}
\begin{proof}
For $1\leq i\leq M$, let
\[
 \chi_i(A)=
 \begin{cases}
 1,&F_i\subseteq A,\\
 0,&F_i\not\subseteq A.
 \end{cases}
\]
Summing directly over the subsets of $V\setminus F_i$ and $V\setminus(F_i\cup F_j)$, we obtain
\begin{equation}\label{eq14}
 L(\chi_i)=\mu_i,\qquad L(\chi_i\chi_j)=\mu_{ij}.
\end{equation}

We first prove that
\begin{equation}\label{eq15}
 \sum_{\substack{A\subseteq V\\X(A)=0}}w(A)
 \leq\exp(-\mu+\Delta/2).
\end{equation}
Let
\[
 c_0=1,\qquad
 c_i=L\left(\prod_{j=1}^i(1-\chi_j)\right)
 \quad(1\leq i\leq M).
\]
Then
\[
 1=c_0\geq c_1\geq\cdots\geq c_M
 =\sum_{\substack{A\subseteq V\\X(A)=0}}w(A)\geq0.
\]
If $c_M=0$, then \eqref{eq15} holds. Now suppose that $c_M>0$.
For $1\leq i\leq M$, let
\[
 I_i=\{j:1\leq j<i,\ F_i\cap F_j\ne\varnothing\},
 \qquad
 J_i=\{j:1\leq j<i,\ F_i\cap F_j=\varnothing\},
\]
\[
 D_i=\prod_{j\in J_i}(1-\chi_j),\qquad
 H_i=\prod_{j\in I_i}(1-\chi_j),\qquad
 B_i=D_iH_i=\prod_{j<i}(1-\chi_j).
\]
Then
\begin{equation}\label{eq16}
 c_{i-1}=L(B_i)>0,\qquad
 c_{i-1}-c_i=L(\chi_iB_i),\qquad
 L(D_i)\geq L(B_i)>0.
\end{equation}

For $A\subseteq V$, we have
\[
 F_j\cap F_i=\varnothing\quad(j\in J_i),\qquad
 D_i(A)=D_i\bigl(A\cap(V\setminus F_i)\bigr).
\]
It follows that
\begin{align}
 L(\chi_iD_i)
 &=\left(\prod_{v\in F_i}p_v\right)
   \sum_{C\subseteq V\setminus F_i}
       \left(\prod_{v\in C}p_v
             \prod_{v\in(V\setminus F_i)\setminus C}(1-p_v)\right)
       D_i(C)\nonumber\\
 &=\mu_i L(D_i).                                           \label{eq17}
\end{align}
For $A\subseteq B\subseteq V$, we have
\[
 \chi_i(A)\chi_j(A)\leq\chi_i(B)\chi_j(B),\qquad
 D_i(A)\geq D_i(B).
\]
By Lemma \ref{lem3} and \eqref{eq14}, we have
\begin{equation}\label{eq18}
 L(\chi_i\chi_jD_i)
 \leq L(\chi_i\chi_j)L(D_i)
 =\mu_{ij}L(D_i).
\end{equation}

Arrange the indices in $I_i$ in increasing order. For every $A\subseteq V$, we have
\[
 1-H_i(A)
 =\sum_{j\in I_i}\chi_j(A)
       \prod_{\substack{\ell\in I_i\\\ell<j}}(1-\chi_\ell(A))
 \leq\sum_{j\in I_i}\chi_j(A).
\]
Since $\chi_i(A)D_i(A)\geq0$, by \eqref{eq16}--
\eqref{eq18}, we have
\begin{align*}
 \frac{c_{i-1}-c_i}{c_{i-1}}
 &=\frac{L(\chi_iB_i)}{L(B_i)}
 \geq\frac{L(\chi_iD_iH_i)}{L(D_i)}\\
 &\geq\frac{L(\chi_iD_i)}{L(D_i)}
       -\sum_{j\in I_i}
             \frac{L(\chi_i\chi_jD_i)}{L(D_i)}\\
 &\geq\mu_i-\sum_{j\in I_i}\mu_{ij}.                        
\end{align*}
Let $r_i=(c_{i-1}-c_i)/c_{i-1}$. Then $0\leq r_i<1$. Since
$\log(1-u)\leq-u$ for $0\leq u<1$, we have
\begin{align*}
 \log c_M
 &=\sum_{i=1}^M\log\frac{c_i}{c_{i-1}}
 =\sum_{i=1}^M\log(1-r_i)\\
 &\leq-\sum_{i=1}^M r_i
 \leq-\sum_{i=1}^M\mu_i+
       \sum_{i=1}^M\sum_{j\in I_i}\mu_{ij}\\
 &=-\mu+\frac{\Delta}{2}.
\end{align*}

We now prove \eqref{eq13}. If $t=0$, then, by
\eqref{eq11}, both sides are $1$. Now suppose that $0<t<1$.
Take distinct elements $z_1,\ldots,z_M$ outside $V$, and let
\[
 Z=\{z_1,\ldots,z_M\},\qquad
 V^+=V\cup Z,\qquad
 F_i^+=F_i\cup\{z_i\}.
\]
On $V^+$, retain the original parameters $p_v$ for $v\in V$ and take $p_{z_i}=t$ for each $z_i$.
For $i\ne j$, we have
\[
 F_i^+\cap F_j^+=F_i\cap F_j,\qquad
 \prod_{v\in F_i^+}p_v=t\mu_i,\qquad
 \prod_{v\in F_i^+\cup F_j^+}p_v=t^2\mu_{ij}.
\]
Thus the two corresponding sums are
\[
 \mu^+=t\mu,\qquad\Delta^+=t^2\Delta.
\]

Fix $A\subseteq V$ and let $Z_A=\{z_i:F_i\subseteq A\}$. Then
\[
 |Z_A|=X(A),\qquad
 \{C\subseteq Z:F_i^+\not\subseteq A\cup C\ (1\leq i\leq M)\}
 =\{C\subseteq Z:C\cap Z_A=\varnothing\}.
\]
It follows that
\begin{align*}
 &\sum_{\substack{C\subseteq Z\\
          F_i^+\not\subseteq A\cup C\ (1\leq i\leq M)}}
          t^{|C|}(1-t)^{M-|C|}\\
 &=
       \prod_{\substack{1\leq i\leq M\\\chi_i(A)=1}}(1-t)
       \prod_{\substack{1\leq i\leq M\\\chi_i(A)=0}}\{t+(1-t)\}
       =(1-t)^{X(A)}.                                     
\end{align*}
Applying \eqref{eq15} to $V^+$ and
$\{F_1^+,\ldots,F_M^+\}$, and then grouping the terms according to $A\subseteq V$, we obtain
\begin{align*}
 \sum_{A\subseteq V}w(A)(1-t)^{X(A)}
 &=\sum_{A\subseteq V}w(A)
     \sum_{\substack{C\subseteq Z\\
          F_i^+\not\subseteq A\cup C\ (1\leq i\leq M)}}
          t^{|C|}(1-t)^{M-|C|}\\
 &\leq\exp(-\mu^++\Delta^+/2)
 =\exp(-t\mu+t^2\Delta/2).
\end{align*}
This proves \eqref{eq13}.

Finally, suppose that $\mu>0$ and take
\[
 t=\frac{\mu}{2(\mu+\Delta)}.
\]
Then $0<t\leq1/2$ and
\[
 -\log(1-t)-t
 =\int_0^t\frac{u}{1-u}\,du
 \leq\int_0^t2u\,du=t^2.
\]
If $X(A)\leq\mu/2$, then
\[
 (1-t)^{X(A)}\geq(1-t)^{\mu/2}.
\]
By \eqref{eq13}, we have
\begin{align*}
 \sum_{\substack{A\subseteq V\\X(A)\leq\mu/2}}w(A)
 &\leq(1-t)^{-\mu/2}
       \sum_{A\subseteq V}w(A)(1-t)^{X(A)}\\
 &\leq\exp\left\{-t\mu+\frac{t^2\Delta}{2}
                         -\frac{\mu}{2}\log(1-t)\right\}\\
 &\leq\exp\left\{-\frac{\mu t}{2}
                         +\frac{(\mu+\Delta)t^2}{2}\right\}\\
 &=\exp\left(-\frac{\mu^2}{8(\mu+\Delta)}\right).
\end{align*}
If $\mu=0$, then the required upper bound $1$ follows directly from \eqref{eq11}.
This completes the proof of Lemma \ref{lem4}.
\end{proof}

Let $0\leq p_i\leq1$ and put
\[
u_i(0)=1-p_i,\qquad u_i(1)=p_i,\qquad
w_m(v)=\prod_{i=1}^m u_i(v_i)
\quad\bigl(v=(v_1,\ldots,v_m)\in\{0,1\}^m\bigr).
\]
For $\mathcal C\subseteq\{0,1\}^m$, let
\[
W_m(\mathcal C)=\sum_{v\in\mathcal C}w_m(v).
\]
Expanding the finite products, we obtain
\begin{align}
W_m(\{0,1\}^m)
&=\prod_{i=1}^m\bigl(u_i(0)+u_i(1)\bigr)=1,
\label{eq19}\\
\sum_{\substack{v\in\{0,1\}^m\\(v_1,\ldots,v_\ell)=a}}w_m(v)
&=w_\ell(a)\prod_{i=\ell+1}^m\bigl(u_i(0)+u_i(1)\bigr)
=w_\ell(a)
\quad\bigl(a\in\{0,1\}^\ell,\ \ell\leq m\bigr).
\label{eq20}
\end{align}

\begin{lemma}\label{lem5}
For every positive integer $n$, let $L_n$ be a positive integer and let
$\mathcal C_n\subseteq\{0,1\}^{L_n}$. If
\begin{equation*}
W_{L_n}(\mathcal C_n)\leq\beta_n,\qquad
\beta_n\geq0,\qquad
\sum_{n=1}^{\infty}\beta_n<\infty,
\end{equation*}
then there exist a positive integer $H$ and a sequence $(\varepsilon_i)_{i\geq1}$ such that
\begin{equation*}
\varepsilon_i\in\{0,1\}\quad(i\geq1),\qquad
(\varepsilon_1,\ldots,\varepsilon_{L_n})\notin\mathcal C_n
\quad(n\geq H).
\end{equation*}
The integer $H$ can be fixed before the finite arrays are chosen.
\end{lemma}

\begin{proof}
By the assumption, first fix a positive integer $H$ such that
\begin{equation}\label{eq21}
\sum_{n\geq H}\beta_n<\frac12.
\end{equation}
For every integer $m\geq H$, let
\[
d_m=\max\{m,L_H,L_{H+1},\ldots,L_m\}.
\]
For $H\leq n\leq m$, let
\[
\mathcal C_n^{(m)}
=\{v\in\{0,1\}^{d_m}:(v_1,\ldots,v_{L_n})\in\mathcal C_n\}.
\]
By \eqref{eq20}, we have
\begin{align}
W_{d_m}(\mathcal C_n^{(m)})
&=\sum_{a\in\mathcal C_n}
  \sum_{\substack{v\in\{0,1\}^{d_m}\\
  (v_1,\ldots,v_{L_n})=a}}w_{d_m}(v)\notag\\
&=\sum_{a\in\mathcal C_n}w_{L_n}(a)
=W_{L_n}(\mathcal C_n)\leq\beta_n.
\label{eq22}
\end{align}
Let
\[
\mathcal G_m
=\{0,1\}^{d_m}\setminus\bigcup_{n=H}^m\mathcal C_n^{(m)}.
\]
By \eqref{eq19}, \eqref{eq21} and \eqref{eq22}, we have
\begin{align*}
W_{d_m}(\mathcal G_m)
&=1-W_{d_m}\left(\bigcup_{n=H}^m\mathcal C_n^{(m)}\right)\\
&\geq1-\sum_{n=H}^mW_{d_m}(\mathcal C_n^{(m)})\\
&\geq1-\sum_{n=H}^m\beta_n
\geq1-\sum_{n\geq H}\beta_n>\frac12.
\end{align*}
Hence we can take
\[
v^{(m)}=(v_1^{(m)},\ldots,v_{d_m}^{(m)})\in\mathcal G_m
\qquad(m\geq H).
\]

Let $I_0=\{m\in\N:m\geq H\}$. Suppose that the infinite set $I_{k-1}$ has been chosen, and let
\[
I_{k,t}=\{m\in I_{k-1}:m\geq k,\ v_k^{(m)}=t\}
\qquad(t=0,1).
\]
Since $d_m\geq m$, the above coordinates are all defined, and
\[
I_{k,0}\cup I_{k,1}=I_{k-1}\cap[k,\infty),\qquad
|I_{k-1}\cap[k,\infty)|=\infty.
\]
Thus we can take $\varepsilon_k\in\{0,1\}$ such that
$|I_{k,\varepsilon_k}|=\infty$, and put $I_k=I_{k,\varepsilon_k}$.
By induction, we obtain
\begin{equation*}
I_0\supseteq I_1\supseteq\cdots,\qquad |I_k|=\infty,\qquad
v_i^{(m)}=\varepsilon_i
\quad(m\in I_k,\ 1\leq i\leq k).
\end{equation*}

Fix $n\geq H$ and put $\ell=L_n$. Since $I_\ell$ is infinite, we can take
\[
m\in I_\ell,\qquad m\geq\max\{n,\ell\}.
\]
By the above induction and $v^{(m)}\in\mathcal G_m$, we have
\begin{align*}
(\varepsilon_1,\ldots,\varepsilon_\ell)
&=(v_1^{(m)},\ldots,v_\ell^{(m)}),\\
H\leq n\leq m,\qquad
v^{(m)}&\notin\mathcal C_n^{(m)},\qquad (\varepsilon_1,\ldots,\varepsilon_\ell)\notin\mathcal C_n.
\end{align*}
This completes the proof of Lemma \ref{lem5}.
\end{proof}

Let $E$ be the set of even squares. Then
\[
E=\{4t^2:t\in\N\},\qquad S=E\cup O.
\]

\begin{lemma}\label{lem6}
For positive integers $t,n$, let
\begin{equation*}
\mu_3(t)=
\sum_{\substack{b_1+b_2+b_3=t\\
 b_i\in O,\ b_i\ne b_j\ (i\ne j)}}p_{b_1}p_{b_2}p_{b_3},
\qquad
\rho_3(n)=\sum_{\substack{e\in E\\e<n}}\mu_3(n-e).
\end{equation*}
The triples in the definition of $\mu_3(t)$ are ordered. For any $\varepsilon>0$, we have
\begin{equation*}
\mu_3(t)\ll_\varepsilon t^{-1/3+\varepsilon},\qquad
\rho_3(n)\ll_\varepsilon n^\varepsilon.
\end{equation*}
For $T\subseteq O$, let
\[
R_{3,T}(t)
=\bigl|\{(b_1,b_2,b_3)\in T^3:
b_1\leq b_2\leq b_3,\ b_1+b_2+b_3=t\}\bigr|.
\]
Write $O_t=O\cap[1,t]$ and let
\[
\theta_3(t)=\sum_{T\subseteq O_t}w_{O_t}(T)R_{3,T}(t).
\]
Then
\begin{equation*}
\theta_3(t)\ll_\varepsilon t^{-1/3+\varepsilon}.
\end{equation*}
\end{lemma}

\begin{proof}
Fix $\varepsilon>0$ and take $\sigma=\varepsilon/10$.
By Lemma \ref{lem1}, for fixed positive integers $c,d$ and an integer $M\leq t$, we have
\[
 \bigl|\{(x,y)\in\mathbb Z^2:cx^2+dy^2=M\}\bigr|
 \leq
 \begin{cases}
 C_{c,d,\sigma}t^\sigma,&1\leq M\leq t,\\
 1,&M=0,\\
 0,&M<0.
 \end{cases}
\]
For $X,Y,Z\in\{2^j:j\geq0\}$ with $X\geq Y\geq Z$, consider
\[
x\in[X,2X),\qquad y\in[Y,2Y),\qquad z\in[Z,2Z),
\qquad x^2+y^2+z^2=t.
\]
Then
\[
\sqrt{t/12}\leq X\leq\sqrt t,\qquad
p_{x^2}p_{y^2}p_{z^2}
\ll_\sigma t^{3\sigma}X^{-2/3}Y^{-2/3}Z^{-2/3}.
\]
Hence, by Lemma \ref{lem1}, we have
\begin{align*}
&\sum_{\substack{x\in[X,2X),\,y\in[Y,2Y),\,z\in[Z,2Z)\\
  x,y,z\ \text{distinct odd}\\x^2+y^2+z^2=t}}
 p_{x^2}p_{y^2}p_{z^2}\\
&\quad\ll_\sigma
 t^{3\sigma}X^{-2/3}Y^{-2/3}Z^{-2/3}
 \sum_{z\in[Z,2Z)}
 \bigl|\{(x,y)\in\mathbb Z^2:x^2+y^2=t-z^2\}\bigr|\\
&\quad\ll_\sigma t^{4\sigma}
 X^{-2/3}Y^{-2/3}Z^{1/3}
\leq t^{4\sigma}X^{-2/3}
\ll t^{-1/3+4\sigma}.                            
\end{align*}
Therefore,
\begin{equation*}
\mu_3(t)
\ll_\sigma(\log(3t))^3t^{-1/3+4\sigma}
\ll_\sigma t^{-1/3+5\sigma}
\leq t^{-1/3+\varepsilon}.
\end{equation*}

To estimate $\rho_3(n)$, fix $y,z$ in the same intervals. Then
$x^2+4u^2=n-y^2-z^2$, and so
\begin{align*}
&\sum_{\substack{x\in[X,2X),\,y\in[Y,2Y),\,z\in[Z,2Z),\,u\geq0\\
  x,y,z\ \text{distinct odd}\\x^2+y^2+z^2+4u^2=n}}
 p_{x^2}p_{y^2}p_{z^2}\\
&\quad\ll_\sigma
 n^{3\sigma}X^{-2/3}Y^{-2/3}Z^{-2/3}
 \sum_{\substack{y\in[Y,2Y)\\z\in[Z,2Z)}}
 \bigl|\{(x,u)\in\mathbb Z^2:x^2+4u^2=n-y^2-z^2\}\bigr|\\
&\quad\ll_\sigma
 n^{4\sigma}X^{-2/3}Y^{1/3}Z^{1/3}
\leq n^{4\sigma}.                                 
\end{align*}
It follows that
\begin{equation*}
\rho_3(n)\ll_\sigma(\log(3n))^3n^{4\sigma}
\ll_\sigma n^{5\sigma}\leq n^\varepsilon.
\end{equation*}

Finally, we have
\begin{align*}
\theta_3(t)
&=\sum_{\substack{b_1\leq b_2\leq b_3,\ b_i\in O\\
                    b_1+b_2+b_3=t}}
       \sum_{\substack{T\subseteq O_t\\\{b_1,b_2,b_3\}\subseteq T}}w_{O_t}(T)
       \\
&=\sum_{\substack{b_1\leq b_2\leq b_3,\ b_i\in O\\
                    b_1+b_2+b_3=t}}
       \prod_{b\in\{b_1,b_2,b_3\}}p_b\\
&=\frac{\mu_3(t)}6+
 \sum_{\substack{a,b\in O,\ a\ne b\\2a+b=t}}p_ap_b
 +\sum_{\substack{a\in O\\3a=t}}p_a,\\
\sum_{\substack{a,b\in O,\ a\ne b\\2a+b=t}}p_ap_b
&\ll_\sigma
t^{-1/3+\sigma}
\bigl|\{(x,y)\in\mathbb Z^2:2x^2+y^2=t\}\bigr|
\ll_\sigma t^{-1/3+2\sigma},\\
\sum_{\substack{a\in O\\3a=t}}p_a
&\ll_\sigma t^{-1/3+\sigma}.                       
\end{align*}
Combining this with the estimate for $\mu_3(t)$, we complete the proof of Lemma \ref{lem6}.
\end{proof}

For $B\subseteq O$ and an integer $n$, let
\begin{align*}
\mathcal R_B(n)=\{(b_1,b_2,b_3,e):
 b_1\leq b_2\leq b_3,\ b_i\in B,\ e\in E, b_1+b_2+b_3+e=n\}.
\end{align*}
For $R=(b_1,b_2,b_3,e)\in\mathcal R_B(n)$, define
\[
V(R)=\{b_1,b_2,b_3\},\qquad
r_B(n;b)=|\{R\in\mathcal R_B(n):b\in V(R)\}|.
\]

If $n\equiv3\pmod4$, then every representation of $n$ as a sum of four squares contains exactly three odd squares and one even square.

\begin{lemma}\label{lem7}
Let
\[
\mathcal I=\{(1,1),(2,1)\},\qquad \mathcal C=\{1,2,3\}.
\]
For a positive integer $n$, define the finite families
\begin{align*}
\mathcal F_n^{(1)}(c)
&=\{(a,e)\in O\times E:ca+e=n,\ ca\geq\sqrt n\},\\
\mathcal F_n^{(2)}(c,d)
&=\{(a,b,e)\in O^2\times E:
a\ne b,\ ca+db+e=n,\ ca+db\geq\sqrt n\},\\
\mathcal F_n^{(3)}
&=\{(b_1,b_2,b_3)\in O^3:
b_1<b_2<b_3,\ b_1+b_2+b_3=n\},
\end{align*}
where $c\in\mathcal C$ and $(c,d)\in\mathcal I$. Let
\[
V(a,e)=\{a\},\quad V(a,b,e)=\{a,b\},\quad
V(b_1,b_2,b_3)=\{b_1,b_2,b_3\},
\]
and take
\[
(k_1,k_2,k_3)=(16,32,8).
\]
For each of these choices of coefficients, we have
\begin{equation*}
\sum_{n\geq1}
\mathcal W\bigl(\nu_T(\mathcal F_n^{(i)})\geq k_i\bigr)
<\infty
\qquad(i=1,2,3).
\end{equation*}

Let $Q\subseteq O$. Suppose that the following quantities are finite
for all $c\in\mathcal C$ and $(c,d)\in\mathcal I$:
\begin{align}
L_1(c)&:=\sup_{n\geq1}
 \nu_Q(\mathcal F_n^{(1)}(c))<\infty,\nonumber\\
L_2(c,d)&:=\sup_{n\geq1}
 \nu_Q(\mathcal F_n^{(2)}(c,d))<\infty,\nonumber\\
L_3&:=\sup_{n\geq1}\nu_Q(\mathcal F_n^{(3)})<\infty.       \label{eq23}
\end{align}
For $n\in\mathbb Z$, let
\begin{align*}
R_{c,d}(n)&=\bigl|\{(a,b)\in Q^2:ca+db=n\}\bigr|,\\
R_{c,E}(n)&=\bigl|\{(a,e)\in Q\times E:ca+e=n\}\bigr|,\\
R_{c,d,E}(n)&=\bigl|\{(a,b,e)\in Q^2\times E:ca+db+e=n\}\bigr|,\\
R_{3,Q}(n)&=\bigl|\{(b_1,b_2,b_3)\in Q^3:
 b_1\leq b_2\leq b_3,\ b_1+b_2+b_3=n\}\bigr|.
\end{align*}
Then
\begin{align}
M_{c,d}&:=\sup_{n\geq0}R_{c,d}(n)<\infty,\quad M_{c,E}:=\sup_{n\geq0}R_{c,E}(n)<\infty,\nonumber\\
M_{c,d,E}&:=\sup_{n\geq0}R_{c,d,E}(n)<\infty,\quad M_3:=\sup_{n\geq0}R_{3,Q}(n)<\infty.                    \label{eq24}
\end{align}
In particular, taking $C_Q=M_{1,1,E}$, we have
\begin{equation}\label{eq25}
r_Q(n;b)\leq C_Q\qquad(n\geq0,\ b\in Q).
\end{equation}
\end{lemma}

\Needspace{8\baselineskip}
\begin{proof}
Let
\[
\lambda_n^{(i)}
=\sum_{F\in\mathcal F_n^{(i)}}\prod_{b\in V(F)}p_b
\qquad(i=1,2,3).
\]
If $(a,e)\in\mathcal F_n^{(1)}(c)$, then
\[
a\geq\frac{\sqrt n}{c}.
\]
Hence, by Lemma \ref{lem1}, we have
\begin{align*}
\lambda_n^{(1)}
&=\sum_{(a,e)\in\mathcal F_n^{(1)}(c)}p_a\\
&\ll_{c,\varepsilon}
n^{-1/6+\varepsilon}
\bigl|\{(x,y)\in\mathbb Z^2:cx^2+4y^2=n\}\bigr|\\
&\ll_{c,\varepsilon}n^{-1/6+2\varepsilon}.            
\end{align*}
Taking $\varepsilon=1/48$, we obtain
\[
\lambda_n^{(1)}\ll_c n^{-1/8}.
\]

For $\mathcal F_n^{(2)}(c,d)$, suppose that the two odd square roots lie in
$[X,2X)$ and $[Y,2Y)$, respectively, where
\[
X,Y\in\{2^j:j\geq0\},\qquad X\geq Y.
\]
Then
\begin{equation*}
4(c+d)X^2\geq\sqrt n,\qquad
X\geq\frac{n^{1/4}}{2\sqrt{c+d}}.
\end{equation*}
Let $(c',d')=(c,d)$ or $(d,c)$ according to the order of the two square roots. Write
$a=x^2$, $b=y^2$ or $a=y^2$, $b=x^2$. By Lemma \ref{lem1}, we have
\begin{align*}
&\sum_{\substack{x\in[X,2X),\,y\in[Y,2Y),\,z\geq0\\
  x,y\ \text{distinct odd}\\c' x^2+d' y^2+4z^2=n}}
 p_{x^2}p_{y^2}\\
&\quad\ll_{c,d,\sigma}
n^{2\sigma}X^{-2/3}Y^{-2/3}
\sum_{y\in[Y,2Y)}
\bigl|\{(x,z)\in\mathbb Z^2:c'x^2+4z^2=n-d'y^2\}\bigr|
\\
&\quad\ll_{c,d,\sigma}
n^{3\sigma}Y X^{-2/3}Y^{-2/3}
=n^{3\sigma}X^{-2/3}Y^{1/3}\\
&\quad\leq n^{3\sigma}X^{-1/3}
\ll_{c,d,\sigma}n^{-1/12+3\sigma}.                   
\end{align*}
Taking $\sigma=1/192$ and summing over the intervals, we obtain
\begin{align*}
\lambda_n^{(2)}
&\ll_{c,d,\sigma}
(\log(3n))^2n^{-1/12+3\sigma}\\
&\ll_{c,d,\sigma}n^{-1/12+4\sigma}
=n^{-1/16}.                                       
\end{align*}

By Lemma \ref{lem6}, taking $\varepsilon=1/12$ in the estimate for $\mu_3(n)$, we have
\begin{equation*}
\lambda_n^{(3)}
=\sum_{\substack{b_1<b_2<b_3\\b_i\in O\\b_1+b_2+b_3=n}}
p_{b_1}p_{b_2}p_{b_3}
=\frac{\mu_3(n)}6
\ll n^{-1/4}.
\end{equation*}
Let
\[
(\alpha_1,\alpha_2,\alpha_3)
=\left(\frac18,\frac1{16},\frac14\right).
\]
The above estimates give finite constants $A_i$ such that
\[
\lambda_n^{(i)}\leq A_i n^{-\alpha_i},
\qquad
\alpha_i k_i=2.
\]
Hence, by Lemma \ref{lem2}, we have
\begin{align*}
\sum_{n\geq1}
\mathcal W\bigl(\nu_T(\mathcal F_n^{(i)})\geq k_i\bigr)
&\leq\frac1{k_i!}\sum_{n\geq1}(\lambda_n^{(i)})^{k_i}\\
&\leq\frac{A_i^{k_i}}{k_i!}
\sum_{n\geq1}n^{-2}<\infty.
\end{align*}
Thus, the series converges.

Now suppose that $Q$ satisfies \eqref{eq23}. For $(c,d)\in\mathcal I$, let
\[
\mathcal P_{c,d}(n)
=\{(a,b)\in O^2:a\ne b,\ ca+db=n\},\qquad V(a,b)=\{a,b\}.
\]
If $(a,b)\in\mathcal P_{c,d}(n)$, then
\[
0\in E,\qquad ca+db=n\geq\sqrt n,
\qquad (a,b,0)\in\mathcal F_n^{(2)}(c,d),
\]
and
\[
V(a,b,0)=V(a,b)=\{a,b\}.
\]
Hence,
\begin{equation*}
\nu_Q(\mathcal P_{c,d}(n))
\leq\nu_Q(\mathcal F_n^{(2)}(c,d))\leq L_2(c,d).
\end{equation*}
Moreover, for every integer $u$, we have
\begin{align*}
\{F\in\mathcal P_{c,d}(n):u\in V(F)\}
&\subseteq\left\{\left(u,\frac{n-cu}{d}\right),
\left(\frac{n-du}{c},u\right)\right\},\\
\bigl|\{F\in\mathcal P_{c,d}(n):u\in V(F)\}\bigr|
&\leq2.
\end{align*}
By this bound and Lemma \ref{lem2}, we have
\begin{align*}
R_{c,d}(n)\leq|&\mathcal P_{c,d}(n)(Q)|+1\leq4\nu_Q(\mathcal P_{c,d}(n))+1\leq4L_2(c,d)+1,\\
M_{c,d}&\leq4L_2(c,d)+1<\infty.                    
\end{align*}

For $n\geq1$, we have
\begin{equation}\label{eq26}
|E\cap[n-\sqrt n,n]|
\leq1+\frac{\sqrt n-\sqrt{n-\sqrt n}}2
=1+\frac{\sqrt n}{2(\sqrt n+\sqrt{n-\sqrt n})}
\leq2.
\end{equation}
If $(a,e),(a,e')\in\mathcal F_n^{(1)}(c)$, then
\[
e=n-ca=e'.
\]
Thus,
\[
|\mathcal F_n^{(1)}(c)(Q)|
=\nu_Q(\mathcal F_n^{(1)}(c)).
\]
It follows that
\begin{align*}
R_{c,E}(n)
&\leq|E\cap[n-\sqrt n,n]|+|\mathcal F_n^{(1)}(c)(Q)|\leq2+L_1(c),\\
M_{c,E}&\leq2+L_1(c)<\infty.                        
\end{align*}

For any integer $u$, we have
\[|\{F\in\mathcal F_n^{(2)}(c,d)(Q):u\in V(F)\}|\leq R_{d,E}(n-cu)+R_{c,E}(n-du)\leq M_{d,E}+M_{c,E}.\]
By Lemma \ref{lem2}, we have
\[
|\mathcal F_n^{(2)}(c,d)(Q)|
\leq2(M_{d,E}+M_{c,E})L_2(c,d).
\]
Therefore,
\begin{align*}
R_{c,d,E}(n)
&\leq R_{c+d,E}(n)
+\sum_{e\in E\cap[n-\sqrt n,n]}R_{c,d}(n-e)
+|\mathcal F_n^{(2)}(c,d)(Q)|\\
&\leq M_{c+d,E}+2M_{c,d}
+2(M_{d,E}+M_{c,E})L_2(c,d),\\
M_{c,d,E}
&\leq M_{c+d,E}+2M_{c,d}
+2(M_{d,E}+M_{c,E})L_2(c,d)<\infty.                
\end{align*}
For $\mathcal F_n^{(3)}$, we have
\[
|\{F\in\mathcal F_n^{(3)}(Q):u\in V(F)\}|
\leq R_{1,1}(n-u)\leq M_{1,1}.
\]
Hence,
\begin{align*}
R_{3,Q}(n)
&\leq|\mathcal F_n^{(3)}(Q)|+R_{2,1}(n)+1\leq3M_{1,1}L_3+M_{2,1}+1,\\
M_3&\leq3M_{1,1}L_3+M_{2,1}+1<\infty.             
\end{align*}
Finally, for any $b\in Q$, we have
\begin{align*}
r_Q(n;b)
&\leq\bigl|\{(u,w,e)\in Q^2\times E:
u\leq w,\ u+w+e=n-b\}\bigr|\\
&\leq R_{1,1,E}(n-b)\leq M_{1,1,E}=C_Q.
\end{align*}
This proves \eqref{eq24} and \eqref{eq25}.
\end{proof}

\begin{lemma}\label{lem8}
For a positive integer $n$, let
\begin{align*}
\mathcal F_n^{(4)}
=\{(b_1,b_2,b_3,e)\in O^3\times E:\ &
 b_1<b_2<b_3,\ b_1<\sqrt n,\\
& b_1+b_2+b_3\geq\sqrt n,\
 b_1+b_2+b_3+e=n\},
\end{align*}
and take $V(b_1,b_2,b_3,e)=\{b_1,b_2,b_3\}$.
Then
\begin{equation*}
\sum_{n\geq1}
\mathcal W\bigl(\nu_T(\mathcal F_n^{(4)})\geq240\bigr)<\infty.
\end{equation*}

For any $T\subseteq O$, let
\begin{equation*}
\mathcal U_T(n)
=\{(b_1,b_2,b_3,e)\in\mathcal R_T(n):
b_1<b_2<b_3,\ b_1\geq\sqrt n\}.
\end{equation*}

Suppose that $Q\subseteq O$ satisfies
\eqref{eq24} and \eqref{eq25} in Lemma \ref{lem7}, and that
\[
L_4:=\sup_{n\geq1}\nu_Q(\mathcal F_n^{(4)})<\infty.
\]
Then there exists a finite constant $K_Q$ such that
\begin{equation*}
|\mathcal R_Q(n)\setminus\mathcal U_Q(n)|
\leq K_Q\qquad(n\geq1).
\end{equation*}
\end{lemma}

\begin{proof}
Let
\[
\lambda_n^{(4)}
=\sum_{F\in\mathcal F_n^{(4)}}p_{b_1}p_{b_2}p_{b_3}.
\]
For $F=(b_1,b_2,b_3,e)\in\mathcal F_n^{(4)}$, write
\[
b_3=x^2,\qquad b_2=y^2,\qquad b_1=z^2,\qquad
s=b_1+b_2+b_3.
\]
Take
\[
x\in[X,2X),\quad y\in[Y,2Y),\quad z\in[Z,2Z),
\qquad
X\geq Y\geq Z,\quad X,Y,Z\in\{2^j:j\geq0\}.
\]
Since $b_1<\sqrt n$, we have $Z<n^{1/4}$.

If $X\geq n^{3/10}$, then by Lemma \ref{lem1}, we have
\begin{align*}
&\sum_{\substack{F\in\mathcal F_n^{(4)}\\
 \sqrt{b_3}\in[X,2X),\,\sqrt{b_2}\in[Y,2Y),\,\sqrt{b_1}\in[Z,2Z)}}
 p_{b_1}p_{b_2}p_{b_3}\\
&\quad\ll_\sigma
n^{3\sigma}X^{-2/3}Y^{-2/3}Z^{-2/3}
\sum_{\substack{y\in[Y,2Y)\\z\in[Z,2Z)}}
\bigl|\{(x,t)\in\mathbb Z^2:x^2+4t^2=n-y^2-z^2\}\bigr|
\\
&\quad\ll_\sigma
n^{4\sigma}X^{-2/3}Y^{1/3}Z^{1/3}
\leq n^{4\sigma}(Z/X)^{1/3}\\
&\quad\leq n^{4\sigma+(1/4-3/10)/3}
=n^{-1/60+4\sigma}.                               
\end{align*}
If $X<n^{3/10}$, then
\[
\sqrt n\leq s\leq12X^2<12n^{3/5},\qquad
n-12n^{3/5}<e\leq n.
\]
For sufficiently large $n$, we have
\begin{align*}
|E\cap[n-12n^{3/5},n]|
&\leq1+\frac{\sqrt n-\sqrt{n-12n^{3/5}}}{2}\\
&=1+\frac{6n^{3/5}}
 {\sqrt n+\sqrt{n-12n^{3/5}}}
\ll n^{1/10}.
\end{align*}
By Lemma \ref{lem6}, for $0<\varepsilon<1/6$, we have
\[
\mu_3(s)\ll_\varepsilon s^{-1/3+2\varepsilon}
\leq n^{-1/6+\varepsilon}
\qquad(\sqrt n\leq s\leq12n^{3/5}).
\]
Thus,
\begin{align*}
\sum_{\substack{F\in\mathcal F_n^{(4)}\\X<n^{3/10}}}
p_{b_1}p_{b_2}p_{b_3}
&\leq
\sum_{\substack{e\in E\\\sqrt n\leq n-e\leq12n^{3/5}}}\mu_3(n-e)
\\
&\ll_\varepsilon n^{1/10}n^{-1/6+\varepsilon}
=n^{-1/15+\varepsilon}.                            
\end{align*}
Summing over the intervals with $X\geq n^{3/10}$ and taking $\sigma=\varepsilon/10$, we obtain
\begin{align*}
\lambda_n^{(4)}
&\ll_\varepsilon
(\log(3n))^3n^{-1/60+4\sigma}
+n^{-1/15+\varepsilon}\ll_\varepsilon n^{-1/60+\varepsilon}.             
\end{align*}
Taking $\varepsilon=1/120$, we may choose a constant $A_5$ such that,
for all $n\geq1$,
\[
\lambda_n^{(4)}\leq A_5n^{-1/120}.
\]
By Lemma \ref{lem2}, we have
\begin{align*}
\sum_{n\geq1}
\mathcal W\bigl(\nu_T(\mathcal F_n^{(4)})\geq240\bigr)
&\leq\frac1{240!}\sum_{n\geq1}(\lambda_n^{(4)})^{240}\\
&\leq\frac{A_5^{240}}{240!}\sum_{n\geq1}n^{-2}<\infty.
\end{align*}
Thus, the series converges.

Now suppose that $Q$ satisfies the stated conditions. By \eqref{eq24}, we have
\begin{align*}
&\bigl|\{(b_1,b_2,b_3,e)\in\mathcal R_Q(n):
  b_1=b_2\ \text{or}\ b_2=b_3\}\bigr|\\
\leq& R_{2,1,E}(n)+R_{3,E}(n)
\leq M_{2,1,E}+M_{3,E}.                            
\end{align*}
By \eqref{eq26}, we have
\begin{align*}
&\bigl|\{(b_1,b_2,b_3,e)\in\mathcal R_Q(n):
 b_1+b_2+b_3<\sqrt n\}\bigr|\\
\leq&
\sum_{e\in E\cap[n-\sqrt n,n]}R_{3,Q}(n-e)
\leq2M_3.                                         
\end{align*}
Moreover, by \eqref{eq25}, we have
\[
|\{F\in\mathcal F_n^{(4)}(Q):b\in V(F)\}|
\leq r_Q(n;b)\leq C_Q.
\]
Combining this with Lemma \ref{lem2}, we obtain
\[
|\mathcal F_n^{(4)}(Q)|
\leq3C_Q\nu_Q(\mathcal F_n^{(4)})
\leq3C_QL_4.
\]
Thus,
\begin{align*}
|\mathcal R_Q(n)\setminus\mathcal U_Q(n)|
&\leq M_{2,1,E}+M_{3,E}+2M_3+|\mathcal F_n^{(4)}(Q)|\\
&\leq M_{2,1,E}+M_{3,E}+2M_3+3C_QL_4.
\end{align*}
Taking
\[
K_Q=M_{2,1,E}+M_{3,E}+2M_3+3C_QL_4<\infty,
\]
we complete the proof of Lemma \ref{lem8}.
\end{proof}

\Needspace{8\baselineskip}
For $B\subseteq O$ and an integer $n$, let
\[
S_B(n)=\bigcup_{R\in\mathcal R_B(n)}V(R).
\]

\begin{lemma}\label{lem9}
For positive integers $m<n$ with $m,n\equiv3\pmod4$, let
\begin{equation*}
 \mathcal F_{m,n}
 =\{(R,R')\in\mathcal U_O(m)\times\mathcal U_O(n):
                         V(R)\cap V(R')\ne\varnothing\},
\end{equation*}
and, for $(R,R')\in\mathcal F_{m,n}$, define
\[
 V(R,R')=V(R)\cup V(R'),\qquad
 M_{m,n}(T)=\nu_T(\mathcal F_{m,n}).
\]
Then
\begin{equation*}
 \sum_{\substack{n\geq1\\n\equiv3\ (4)}}
 \ \sum_{\substack{1\leq m<n\\m\equiv3\ (4)}}
       \mathcal W\bigl(M_{m,n}(T)\geq96\bigr)<\infty.
\end{equation*}

Moreover, suppose that $Q\subseteq O$ and that there are constants $C\geq1$ and $K\geq0$ such that
\[
 r_Q(n;b)\leq C\quad(n\geq0,\ b\in Q),\qquad
 |\mathcal R_Q(n)\setminus\mathcal U_Q(n)|\leq K\quad(n\geq1).
\]
If
\begin{equation}\label{eq27}
 K_0:=\sup_{\substack{1\leq m<n\\m,n\equiv3\ (4)}}M_{m,n}(Q)<\infty,
\end{equation}
then, taking $D=30CK_0+6K$, we have
\begin{equation*}
 |S_Q(m)\cap S_Q(n)|\leq D
 \qquad(m\ne n,\ m,n\equiv3\pmod4).
\end{equation*}
\end{lemma}
\begin{proof}
Let $m<n$ and $m,n\equiv3\pmod4$. Every odd square occurring in a member of $\mathcal F_{m,n}$
is at most $n$. Hence all the following weighted sums can be computed using a finite set $H\supseteq O\cap[0,n]$.
For $s=1,2,3$, let
\[
 \Lambda_s(m,n)=
 \sum_{\substack{R\in\mathcal U_O(m),\ R'\in\mathcal U_O(n)\\
                  |V(R)\cap V(R')|=s}}
       \prod_{b\in V(R)\cup V(R')}p_b.
\]
Fix $0<\xi<1/96$. First, suppose that $s=1$ and let $a$ be the common odd square.
The other two odd squares $d,f$ in the representation of $n$ satisfy
\[
 d,f\geq\sqrt n,\qquad d<f,\qquad d+f+e'=n-a,\qquad e'\in E.
\]
Let $\sqrt f,\sqrt d$ lie in $[X,2X)$ and $[Y,2Y)$, respectively,
where $X,Y$ are nonnegative integer powers of $2$. Then
\[
 X\geq Y,\qquad X\gg n^{1/4},\qquad XY\leq n.
\]
By Lemma \ref{lem1}, for fixed $\sqrt d$, the number of pairs $(\sqrt f,\sqrt{e'}/2)$
is $O_\xi(n^\xi)$. Since
$p_{x^2}\ll_\xi x^{-2/3+\xi}$, the weighted sum over these intervals is at most
\[
 O_\xi\left(n^\xi YX^{-2/3+\xi}Y^{-2/3+\xi}\right)
 =O_\xi\left(n^\xi(XY)^\xi X^{-2/3}Y^{1/3}\right)
 \ll_\xi n^{2\xi}X^{-2/3}Y^{1/3}.
\]
Hence,
\begin{align*}
 L(n,a)
 &:=\sum_{\substack{d,f\in O,\ d<f,\ d,f\geq\sqrt n\\
                    d+f+e'=n-a,\ e'\in E}}p_dp_f \\
 &\ll_\xi n^{2\xi}
       \sum_{\substack{X\geq Y\\X\gg n^{1/4}}}
            X^{-2/3}Y^{1/3} \\
 &\leq n^{2\xi}
       \sum_{\substack{X\geq Y\\X\gg n^{1/4}}}X^{-1/3}
 \ll_\xi n^{-1/12+3\xi}.                                  
\end{align*}
Here the sums involve only $O((\log n)^2)$ pairs of intervals. By Lemma \ref{lem6}, we have
\begin{align*}
 \Lambda_1(m,n)
 &\leq
 \sum_{R\in\mathcal U_O(m)}
       \left(\prod_{b\in V(R)}p_b\right)
       \sum_{a\in V(R)}L(n,a) \\
 &\ll_\xi \rho_3(m)n^{-1/12+3\xi}
 \ll_\xi n^{-1/12+4\xi}.                                   
\end{align*}

Next, suppose that $s=2$ and let $a,b$ be the two common odd squares. The third odd square in the representation of $n$ satisfies
\[
 d+e'=n-a-b,\qquad d\geq\sqrt n,\qquad e'\in E.
\]
By Lemma \ref{lem1} and $p_d\ll_\xi d^{-1/3+\xi}$, we have
\begin{align*}
 \sum_{\substack{d\in O,\ d\geq\sqrt n\\d+e'=n-a-b,\ e'\in E}}p_d
 &\ll_\xi n^\xi n^{-1/6+\xi}
 =n^{-1/6+2\xi}, \\
 \Lambda_2(m,n)
 &\ll_\xi \rho_3(m)n^{-1/6+2\xi}
 \ll_\xi n^{-1/6+3\xi}.                                   
\end{align*}

Finally, suppose that $s=3$. Writing $e=4u^2$ and $e'=4v^2$, we have
\[
 4(v-u)(v+u)=n-m,\qquad 0\leq u<v.
\]
Therefore,
\[
 \bigl|\{(e,e')\in E^2:e'-e=n-m\}\bigr|
 \leq\tau\bigl((n-m)/4\bigr)\ll_\xi n^\xi.
\]
Moreover, since $R'\in\mathcal U_O(n)$, we have
\[
 T=m-e=n-e'=\sum_{b\in V(R')}b\geq3\sqrt n.
\]
By Lemma \ref{lem6}, we have
\begin{align*}
 \Lambda_3(m,n)
 &\leq
 \sum_{\substack{e,e'\in E\\e'-e=n-m\\m-e\geq3\sqrt n}}
          \mu_3(m-e) \\
 &\ll_\xi n^\xi
       \max_{3\sqrt n\leq T\leq m}T^{-1/3+\xi}
 \ll_\xi n^{-1/6+2\xi}.                                   
\end{align*}
If the interval above is empty, then the corresponding sum is zero. Combining the above estimates for $\Lambda_1,\Lambda_2,\Lambda_3$, we obtain
\begin{equation*}
 \Lambda(m,n):=
 \sum_{F\in\mathcal F_{m,n}}\prod_{b\in V(F)}p_b
 =\sum_{s=1}^3\Lambda_s(m,n)
 \ll_\xi n^{-1/12+4\xi}\ll n^{-1/24}.
\end{equation*}
By Lemma \ref{lem2}, we have
\begin{equation*}
 \mathcal W\bigl(M_{m,n}(T)\geq96\bigr)
 \leq\frac{\Lambda(m,n)^{96}}{96!}\ll n^{-4}.
\end{equation*}
It follows that
\begin{align*}
 \sum_{\substack{n\geq1\\n\equiv3\ (4)}}
 \ \sum_{\substack{1\leq m<n\\m\equiv3\ (4)}}
       \mathcal W\bigl(M_{m,n}(T)\geq96\bigr)
 &\ll\sum_{n\geq1}n\cdot n^{-4}
 =\sum_{n\geq1}n^{-3}<\infty.
\end{align*}
Thus, the series converges.

Now suppose that $Q$ satisfies the conditions of the lemma. Let
\[
 T_Q(t)=\bigcup_{R\in\mathcal U_Q(t)}V(R),
 \qquad I=T_Q(m)\cap T_Q(n).
\]
For each $x\in I$, choose
\[
 R_x\in\mathcal U_Q(m),\qquad
 R'_x\in\mathcal U_Q(n),\qquad
 x\in V(R_x)\cap V(R'_x),
\]
and let $W_x=V(R_x)\cup V(R'_x)$. Then $|W_x|\leq5$.
For each $y\in Q$, we have
\begin{align*}
 |\{x\in I:y\in V(R_x)\}|
 &\leq
 \sum_{\substack{R\in\mathcal U_Q(m)\\y\in V(R)}}
       |\{x\in I:R_x=R\}|\leq3r_Q(m;y)\leq3C,
\end{align*}
 \[|\{x\in I:y\in V(R'_x)\}|\leq3r_Q(n;y)\leq3C.\]

Hence,
\[
 |\{x\in I:y\in W_x\}|\leq6C.
\]
Applying Lemma \ref{lem2} to the family $(W_x)_{x\in I}$ indexed by $x$,
we can choose $I'\subseteq I$ such that
\[
 |I'|\geq\frac{|I|}{30C},\qquad
 W_x\cap W_y=\varnothing\quad(x,y\in I',\ x\ne y).
\]
Each pair of representations corresponds to at most three values of $x$. Since the chosen sets are pairwise disjoint, the corresponding pairs of representations are distinct.
By \eqref{eq27}, we have
\[
 \frac{|T_Q(m)\cap T_Q(n)|}{30C}
 \leq|I'|\leq M_{m,n}(Q)\leq K_0.
\]
Moreover, by the second bound in the lemma, we have
\[
 |S_Q(t)\setminus T_Q(t)|
 \leq3|\mathcal R_Q(t)\setminus\mathcal U_Q(t)|\leq3K.
\]
Therefore,
\begin{align*}
 |S_Q(m)\cap S_Q(n)|
 &\leq|T_Q(m)\cap T_Q(n)|
       +|S_Q(m)\setminus T_Q(m)|
       +|S_Q(n)\setminus T_Q(n)|\\
 &\leq30CK_0+3K+3K=D.
\end{align*}
This completes the proof of Lemma \ref{lem9}.
\end{proof}

For $B\subseteq O$ and an integer $n$, let
\[
r_B(n)=|\mathcal R_B(n)|.
\]

\begin{lemma}\label{lem10}
For $n\geq1$, let
\[
 \mathcal F_n^*
 =\{(b_1,b_2,b_3,e)\in\mathcal R_O(n):b_1<b_2<b_3\},
 \qquad M_n(T)=\nu_T(\mathcal F_n^*).
\]
Take $\eta=1/2000$ and let $k_n=\lceil n^{\eta/2}\rceil$. Then
\begin{equation*}
 \sum_{n=1}^\infty\mathcal W\bigl(M_n(T)\geq k_n\bigr)<\infty.
\end{equation*}

Moreover, suppose that $Q\subseteq O$ satisfies the conditions in Lemmas \ref{lem7} and \ref{lem8},
and take the corresponding constants $C\geq1$ and $K\geq0$ such that
\[
 r_Q(n;b)\leq C\quad(n\geq0,\ b\in Q),\qquad
 |\mathcal R_Q(n)\setminus\mathcal U_Q(n)|\leq K\quad(n\geq1).
\]
If $M_n(Q)<k_n$ for all sufficiently large $n$, then there exists $n_0$ such that
\begin{equation*}
 r_Q(n)\leq n^{1/2000}\qquad(n\geq n_0).
\end{equation*}
\end{lemma}
\begin{proof}
By Lemma \ref{lem6}, for sufficiently large $n$, we have
\begin{equation*}
 \lambda_n^*:=
 \sum_{R\in\mathcal F_n^*}\prod_{b\in V(R)}p_b
 \leq\rho_3(n)
 \ll_\eta n^{\eta/8}\leq n^{\eta/4}.
\end{equation*}
By Lemma \ref{lem2} and $k!\geq(k/e)^k$, we have
\begin{align*}
 \mathcal W\bigl(M_n(T)\geq k_n\bigr)
 &\leq\frac{(\lambda_n^*)^{k_n}}{k_n!}
 \leq\left(\frac{e n^{\eta/4}}{k_n}\right)^{k_n}\\
 &\leq\left(n^{-\eta/8}\right)^{k_n}
 \leq\exp\left(-\frac{\eta}{8}n^{\eta/2}\log n\right).
\end{align*}
The sum of the right-hand side over $n$ converges. The finitely many smaller values of $n$ do not affect convergence.
Thus, the stated series converges.

Now suppose that $Q$ satisfies the conditions of the lemma. By Lemma \ref{lem2}, we have
\begin{equation*}
 |\mathcal F_n^*(Q)|
 \leq3CM_n(Q)<3Ck_n
  \qquad(n\ \text{sufficiently large}).
\end{equation*}
A representation in which the three odd squares are not distinct does not belong to $\mathcal U_Q(n)$. Hence,
\[
 0\leq r_Q(n)-|\mathcal F_n^*(Q)|
 \leq|\mathcal R_Q(n)\setminus\mathcal U_Q(n)|\leq K.
\]
Combining the above two inequalities, we obtain
\begin{align*}
 r_Q(n)
 &\leq3C\lceil n^{\eta/2}\rceil+K\leq6Cn^{\eta/2}+K\leq n^\eta
\end{align*}
for sufficiently large $n$.
\end{proof}

For $B\subseteq O$ and an integer $n$, let
\[
q_B(n)=|\{\{b,c\}:b,c\in B,\ b<c,\ n-b-c\in E+E\}|.
\]
Each pair of odd squares $\{b,c\}$ is counted only once in $q_B(n)$.

\begin{lemma}\label{lem11}
There exist absolute constants $c_0,c_1>0$ such that, for every sufficiently large $n\equiv3\pmod4$, we have
\begin{equation*}
 \mathcal W\left(r_T(n)<\frac{c_0}{2}(\log n)^3\right)
 \leq\exp\bigl(-c_1(\log n)^3\bigr).
\end{equation*}
There exists an absolute constant $c_2>0$ such that, for every sufficiently large
$n\equiv2\pmod4$, we have
\begin{equation*}
 \mathcal W\bigl(q_T(n)<n^{5/16}\bigr)
 \leq\exp(-c_2 n^{1/12}).
\end{equation*}
The sums of the two right-hand sides over $n$ both converge.
\end{lemma}
\begin{proof}

Let
\[
 R_4(n)=|\{(x_1,x_2,x_3,x_4)\in\mathbb Z^4:
                     x_1^2+x_2^2+x_3^2+x_4^2=n\}|.
\]
By Jacobi's formula (see \cite{Grosswald}), we have
\begin{equation}\label{eq28}
 R_4(n)=8\sum_{\substack{d\mid n\\4\nmid d}}d,\qquad
 8n\leq R_4(n)\ll_\xi n^{1+\xi}\quad(4\nmid n).
\end{equation}
By Lemma~\ref{lem1}, for fixed positive integers $c,d$ and $0\leq t\leq n$, we have
\begin{equation}\label{eq29}
 |\{(x,y)\in\mathbb Z^2:cx^2+dy^2=t\}|
 \ll_{c,d,\xi}n^\xi.
\end{equation}
When $t=0$, the only solution is $(x,y)=(0,0)$.

For sufficiently large $n$, let
\[
 O_n=O\cap[0,n],\qquad p=n^{-1/3}\log n,\qquad
 w_{n,p}(T)=p^{|T|}(1-p)^{|O_n|-|T|}\quad(T\subseteq O_n).
\]
Let $g(t)=t^{-1/3}\log(3t)$. Since
\[
 g'(t)=t^{-4/3}\left(1-\frac13\log(3t)\right),
\]
we have
\begin{align*}
 0<p&<1,\qquad
 \min_{1\leq t\leq n}g(t)=\min\{g(1),g(n)\},\\
 \min_{b\in O_n}p_b
 &\geq\min\{1,\log3,n^{-1/3}\log(3n)\}\geq p.
\end{align*}
If $X(T)$ is nondecreasing with respect to set inclusion, then by
\eqref{eq12}, for every real number $a$, we have
\begin{equation}\label{eq30}
 \mathcal W(X(T)<a)
 \leq\sum_{\substack{T\subseteq O_n\\X(T)<a}}w_{n,p}(T).
\end{equation}

First, assume that $n\equiv3\pmod4$. Let
\[
 \mathcal F_3(n)=
 \bigl\{\{b_1,b_2,b_3\}\subseteq O:
      b_1<b_2<b_3,\ n-b_1-b_2-b_3\in E\bigr\}.
\]
Every representation of $n$ as a sum of four squares contains exactly three odd squares. The number of representations in which these three odd squares are not distinct is at most
\[
 O\left(
 \sum_{|x|\leq\sqrt n}
   |\{(y,z)\in\mathbb Z^2:y^2+4z^2=n-2x^2\}|
 \right)
 =O_\xi(n^{1/2+\xi}).
\]
For each $F\in\mathcal F_3(n)$, the remaining even square is uniquely determined. Counting signs and orderings gives
a multiplicity of at most $2^4\cdot4!$. By \eqref{eq28}, we have
\begin{equation}\label{eq31}
 \frac{8n-O_\xi(n^{1/2+\xi})}{2^4\cdot4!}
 \leq|\mathcal F_3(n)|
 \leq R_4(n)\ll_\xi n^{1+\xi}.
\end{equation}
Take $0<\xi<1/12$. For sufficiently large $n$, we have
\[
 |\mathcal F_3(n)|\geq c_0n.
\]
For distinct odd squares $b,c$, by \eqref{eq29}, we have
\begin{align*}
 |\{F\in\mathcal F_3(n):b\in F\}|
 &\leq
 \sum_{1\leq y\leq\sqrt n}
    |\{(z,t)\in\mathbb Z^2:z^2+4t^2=n-b-y^2\}|
 \ll_\xi n^{1/2+\xi}, \\
 |\{F\in\mathcal F_3(n):b,c\in F\}|
 &\leq
 |\{(z,t)\in\mathbb Z^2:z^2+4t^2=n-b-c\}|
 \ll_\xi n^\xi.                                             
\end{align*}
Therefore,
\begin{align}
 |\{(F,G)\in\mathcal F_3(n)^2:|F\cap G|=1\}|
 &\ll_\xi|\mathcal F_3(n)|n^{1/2+\xi}
 \ll_\xi n^{3/2+2\xi},\nonumber\\
 |\{(F,G)\in\mathcal F_3(n)^2:|F\cap G|=2\}|
 &\ll_\xi|\mathcal F_3(n)|n^\xi
 \ll_\xi n^{1+2\xi}.                                        \label{eq32}
\end{align}
For $T\subseteq O_n$, let
\[
 X_3(T)=|\{F\in\mathcal F_3(n):F\subseteq T\}|.
\]
Then
\[
 X_3(T)\leq r_T(n),\qquad
 \sum_{T\subseteq O_n}w_{n,p}(T)X_3(T)
 =|\mathcal F_3(n)|p^3=:\mu_3^*.
\]
By \eqref{eq31} and \eqref{eq32}, we have
\begin{align*}
 \mu_3^*&\geq c_0(\log n)^3,\\
 \Delta_3
 &:=\sum_{\substack{F,G\in\mathcal F_3(n)\\F\ne G,\ F\cap G\ne\varnothing}}
        p^{|F\cup G|}\\
 &\ll_\xi n^{3/2+2\xi}p^5+n^{1+2\xi}p^4\\
 &=n^{-1/6+2\xi}(\log n)^5+
       n^{-1/3+2\xi}(\log n)^4=o(1).
\end{align*}
By \eqref{eq30} and Lemma~\ref{lem4}, we have
\begin{align*}
 \mathcal W\left(r_T(n)<\frac{c_0}{2}(\log n)^3\right)
 &\leq\mathcal W\left(X_3(T)<\frac{c_0}{2}(\log n)^3\right)\\
 &\leq\sum_{\substack{T\subseteq O_n\\X_3(T)\leq\mu_3^*/2}}w_{n,p}(T)\\
 &\leq\exp\left(-\frac{(\mu_3^*)^2}{8(\mu_3^*+\Delta_3)}\right)\\
 &\leq\exp\bigl(-c_1(\log n)^3\bigr).
\end{align*}

Next, assume that $n\equiv2\pmod4$. Take $\xi=1/192$, and let
\[
 \mathcal F_2(n)=
 \bigl\{\{b,c\}\subseteq O:b<c,\ n-b-c\in E+E\bigr\}.
\]
Every representation of $n$ as a sum of four squares now contains exactly two odd squares. The number of representations in which these two odd squares are equal is
\[
 O\left(
 \sum_{|x|\leq\sqrt n}
  |\{(y,z)\in\mathbb Z^2:4y^2+4z^2=n-2x^2\}|
 \right)
 =O_\xi(n^{1/2+\xi/2}).
\]
For each fixed $\{b,c\}$, the number of representations of the remainder as a sum of two even squares satisfies
\[
 |\{(y,z)\in\mathbb Z^2:4y^2+4z^2=n-b-c\}|
 \ll_\xi n^{\xi/2}.
\]
Hence, by \eqref{eq28}, for sufficiently large $n$, we have
\begin{align}
 |\mathcal F_2(n)|
 &\geq
 \frac{8n-C_\xi n^{1/2+\xi/2}}{C'_\xi n^{\xi/2}}
 \geq c_\xi n^{1-\xi/2}\geq n^{1-\xi},\nonumber\\
 |\mathcal F_2(n)|
 &\leq\binom{|O\cap[0,n]|}{2}\ll n,\nonumber\\
 |\{F\in\mathcal F_2(n):b\in F\}|
 &\leq|O\cap[0,n]|\ll\sqrt n.                              \label{eq33}
\end{align}
For $T\subseteq O_n$, let
\[
 X_2(T)=|\{F\in\mathcal F_2(n):F\subseteq T\}|=q_T(n).
\]
By \eqref{eq33}, we have
\begin{align*}
 \mu_2^*&:=\sum_{T\subseteq O_n}w_{n,p}(T)X_2(T)
          =|\mathcal F_2(n)|p^2,\\
 n^{1/3-\xi}(\log n)^2
 &\leq\mu_2^*\ll n^{1/3}(\log n)^2,\\
 \Delta_2
 &:=\sum_{\substack{F,G\in\mathcal F_2(n)\\F\ne G,\ F\cap G\ne\varnothing}}
       p^{|F\cup G|}\\
 &\leq p^3\sum_{b\in O_n}
       |\{F\in\mathcal F_2(n):b\in F\}|^2\\
 &\ll n^{3/2}p^3=n^{1/2}(\log n)^3.
\end{align*}
Since
\[
 \frac13-\xi-\frac5{16}=\frac1{64},\qquad
 \frac16-2\xi=\frac5{32}>\frac1{12},
\]
we have
\begin{align*}
 \frac{\mu_2^*}{2n^{5/16}}
 &\geq\frac12n^{1/64}(\log n)^2
       \longrightarrow\infty,\\
 \frac{(\mu_2^*)^2}{\mu_2^*+\Delta_2}
 &\gg_\xi
 \frac{n^{2/3-2\xi}(\log n)^4}
      {n^{1/3}(\log n)^2+n^{1/2}(\log n)^3}\\
 &\gg n^{5/32}\log n
 \gg n^{1/12}.
\end{align*}
Again, by \eqref{eq30} and Lemma~\ref{lem4}, we have
\begin{align*}
 \mathcal W\bigl(q_T(n)<n^{5/16}\bigr)
 &\leq\sum_{\substack{T\subseteq O_n\\X_2(T)\leq\mu_2^*/2}}w_{n,p}(T)\\
 &\leq\exp\left(-\frac{(\mu_2^*)^2}{8(\mu_2^*+\Delta_2)}\right)\\
 &\leq\exp(-c_2 n^{1/12}).
\end{align*}
Finally,
\[
 \sum_{n\geq2}\exp\bigl(-c_1(\log n)^3\bigr)<\infty,
 \qquad
 \sum_{n\geq1}\exp(-c_2 n^{1/12})<\infty.
\]
This completes the proof of Lemma~\ref{lem11}.
\end{proof}

For $X\subseteq\N$, we define
\[
X(x)=|X\cap[0,x]|.
\]

\begin{lemma}\label{lem12}
There exist a set $B\subseteq O$ and finite constants $C,D$ such that
\begin{equation*}
B(x)\leq x^{1/5}\qquad(x\ \text{sufficiently large}),
\end{equation*}
\begin{equation*}
3b\notin3(B\setminus\{b\})\qquad(b\in B),
\end{equation*}
and
\begin{align*}
r_B(n)&\longrightarrow\infty
&&(n\longrightarrow\infty,\ n\equiv3\pmod4),\\
r_B(n)&\leq n^{1/2000}
&&(n\ \text{sufficiently large}),\\
r_B(n;b)&\leq C
&&(n\geq0,\ b\in B),\\
|S_B(m)\cap S_B(n)|&\leq D
&&(m\ne n,\ m,n\equiv3\pmod4),\\
q_B(n)&\geq n^{3/10}
&&(n\equiv2\pmod4\ \text{sufficiently large}).
\end{align*}
\end{lemma}

\begin{proof}
For $b\in O$, let $H_b'=O\cap[1,3b]$, and consider the condition
\[
\Psi_b(T):\qquad b\in T,\quad3b\in3(T\setminus\{b\}).
\]
Writing $T=U\cup\{b\}$, where $U\subseteq H_b'\setminus\{b\}$, we have
\begin{align*}
\mathcal W(\Psi_b)
&=p_b\sum_{\substack{U\subseteq H_b'\setminus\{b\}\\3b\in3U}}
w_{H_b'\setminus\{b\}}(U)\\
&\leq p_b\sum_{U\subseteq H_b'\setminus\{b\}}
w_{H_b'\setminus\{b\}}(U)R_{3,U}(3b)\\
&=p_b\sum_{\substack{c_1\leq c_2\leq c_3,\ c_i\in O\setminus\{b\}\\
c_1+c_2+c_3=3b}}
\prod_{c\in\{c_1,c_2,c_3\}}p_c\\
&\leq p_b\theta_3(3b)
\ll_\varepsilon b^{-2/3+\varepsilon}.
\end{align*}
Here we use \eqref{eq7} and Lemma~\ref{lem6}, both with parameter $\varepsilon/2$.
Let $b_n=(2n-1)^2$, and take $\varepsilon=1/12$. Then
\begin{equation}\label{eq34}
\sum_{n\geq1}\mathcal W(\Psi_{b_n})
\ll\sum_{n\geq1}(2n-1)^{-7/6}<\infty.
\end{equation}

For every positive integer $n$, let $\Phi_n(T)$ mean that at least one of the following conditions holds:
\begin{equation}\label{eq35}
\begin{aligned}
&\nu_T(\mathcal F_n^{(1)}(c))\geq16
&&\text{for some }c\in\mathcal C,\\
&\nu_T(\mathcal F_n^{(2)}(c,d))\geq32
&&\text{for some }(c,d)\in\mathcal I,\\
&\nu_T(\mathcal F_n^{(3)})\geq8,\qquad
 \nu_T(\mathcal F_n^{(4)})\geq240,\\
&\max_{\substack{1\leq m<n\\m,n\equiv3\ (4)}}M_{m,n}(T)\geq96,\\
&M_n(T)\geq\lceil n^{1/4000}\rceil,\\
&r_T(n)<\frac{c_0}{2}(\log n)^3
&&n\equiv3\pmod4,\\
&q_T(n)<n^{5/16}
&&n\equiv2\pmod4,\\
&\Psi_{b_n}(T).
\end{aligned}
\end{equation}
The maximum over an empty set is taken to be $0$. Each condition with a congruence restriction is included only when that restriction holds.

By \eqref{eq9}, Lemmas~\ref{lem7}--\ref{lem11} and
\eqref{eq34}, we have
\begin{align*}
\sum_{n\geq1}\mathcal W(\Phi_n)
&\leq\sum_{c\in\mathcal C}\sum_{n\geq1}
 \mathcal W\bigl(\nu_T(\mathcal F_n^{(1)}(c))\geq16\bigr)\\
&\quad+\sum_{(c,d)\in\mathcal I}\sum_{n\geq1}
 \mathcal W\bigl(\nu_T(\mathcal F_n^{(2)}(c,d))\geq32\bigr)\\
&\quad+\sum_{n\geq1}\mathcal W\bigl(\nu_T(\mathcal F_n^{(3)})\geq8\bigr)
 +\sum_{n\geq1}\mathcal W\bigl(\nu_T(\mathcal F_n^{(4)})\geq240\bigr)\\
&\quad+\sum_{\substack{n\geq1\\n\equiv3\ (4)}}
 \ \sum_{\substack{1\leq m<n\\m\equiv3\ (4)}}
 \mathcal W\bigl(M_{m,n}(T)\geq96\bigr)\\
&\quad+\sum_{n\geq1}\mathcal W\bigl(M_n(T)\geq\lceil n^{1/4000}\rceil\bigr)\\
&\quad+\sum_{\substack{n\geq1\\n\equiv3\ (4)}}
 \mathcal W\left(r_T(n)<\frac{c_0}{2}(\log n)^3\right)\\
&\quad+\sum_{\substack{n\geq1\\n\equiv2\ (4)}}
 \mathcal W\bigl(q_T(n)<n^{5/16}\bigr)
 +\sum_{n\geq1}\mathcal W(\Psi_{b_n})<\infty.
\end{align*}

Let $L_n=3n$. Since
\[
b_{3n}-3b_n=(6n-1)^2-3(2n-1)^2=24n^2-2>0,
\qquad b_{3n}\geq n,
\]
the condition $\Phi_n$ depends only on $b_1,\ldots,b_{L_n}$. Let
\[
p_i=p_{b_i},\qquad
\mathcal C_n=\left\{v\in\{0,1\}^{L_n}:
 \Phi_n\bigl(\{b_i:1\leq i\leq L_n,\ v_i=1\}\bigr)
 \ \text{holds}\right\}.
\]
By \eqref{eq8}, we have
\[
W_{L_n}(\mathcal C_n)=\mathcal W(\Phi_n),\qquad
\sum_{n\geq1}W_{L_n}(\mathcal C_n)<\infty.
\]
By Lemma~\ref{lem5}, we may first fix a positive integer $H$ and then choose
$(\varepsilon_i)_{i\geq1}$ such that
\begin{equation}\label{eq36}
Q=\{b_i:\varepsilon_i=1\},\qquad
\{n\geq1:\Phi_n(Q)\ \text{holds}\}\subseteq[1,H).
\end{equation}

Let $\mathcal F_n$ be any one of the families in the first three lines of \eqref{eq35},
and let $k$ be the integer in the corresponding inequality. Then
\begin{align*}
\nu_Q(\mathcal F_n)&<k\qquad(n\geq H),\\
\nu_Q(\mathcal F_n)&\leq|\mathcal F_n|\qquad(1\leq n<H),
\end{align*}
and so
\[\sup_{n\geq1}\nu_Q(\mathcal F_n)\leq k-1+\sum_{1\leq n<H}|\mathcal F_n|<\infty.\]

Hence $L_1(c)$, $L_2(c,d)$, $L_3$ and $L_4$ are all finite. Moreover,
\begin{align*}
K_0&:=\sup_{\substack{1\leq m<n\\m,n\equiv3\ (4)}}M_{m,n}(Q)\\
&\leq95+
\sum_{\substack{1\leq m<n<H\\m,n\equiv3\ (4)}}
|\mathcal F_{m,n}|<\infty.
\end{align*}
By Lemmas~\ref{lem7}--\ref{lem9}, we may choose $C\geq1$, $K\geq0$ and
$D=30CK_0+6K$ such that
\begin{align}
r_Q(n;b)&\leq C\qquad(n\geq0,\ b\in Q),\notag\\
|\mathcal R_Q(n)\setminus\mathcal U_Q(n)|&\leq K
 \qquad(n\geq1),\notag\\
|S_Q(m)\cap S_Q(n)|&\leq D
\qquad(m\ne n,\ m,n\equiv3\pmod4).\label{eq37}
\end{align}
By \eqref{eq36} and Lemma~\ref{lem10}, there exists a positive integer $n_0$ such that
\begin{equation*}
M_n(Q)<\lceil n^{1/4000}\rceil\quad(n\geq H),\qquad
r_Q(n)\leq n^{1/2000}\quad(n\geq n_0).
\end{equation*}
By \eqref{eq35} and \eqref{eq36}, we have
\begin{align}
r_Q(n)&\geq\frac{c_0}{2}(\log n)^3
&& (n\geq H,\ n\equiv3\pmod4),\notag\\
q_Q(n)&\geq n^{5/16}
&& (n\geq H,\ n\equiv2\pmod4).\label{eq38}
\end{align}

Let $\eta=1/2000$ and
\[
C_0=\sum_{0\leq n<n_0}r_Q(n)<\infty.
\]
For sufficiently large real $x$, we have
\begin{align*}
\binom{Q(x)+2}{3}E(x)
&\leq\sum_{0\leq n\leq4x}r_Q(n)\notag\\
&\leq C_0+\sum_{n_0\leq n\leq4x}n^\eta
\leq C_0+(4x)^{1+\eta},\notag\\
E(x)&=\left\lfloor\frac{\sqrt x}{2}\right\rfloor+1
\geq\frac{\sqrt x}{2},\notag\\
\binom{Q(x)+2}{3}
&=\frac{Q(x)(Q(x)+1)(Q(x)+2)}6\geq\frac{Q(x)^3}6.
\end{align*}
It follows that
\begin{align*}
\frac{Q(x)^3\sqrt x}{12}&\leq C_0+(4x)^{1+\eta},
\end{align*}
and so
\begin{align}
\frac{Q(x)}{x^{1/5}}&\ll x^{-199/6000}\longrightarrow0.
\label{eq39}
\end{align}
Therefore, $Q(x)\leq x^{1/5}$ for all sufficiently large $x$.

Let
\[
F_0=\{b\in Q:3b\in3(Q\setminus\{b\})\},\qquad
B=Q\setminus F_0.
\]
By \eqref{eq36}, we have
\begin{equation*}
F_0\subseteq\{b_1,\ldots,b_{H-1}\},\qquad
|F_0|\leq H-1<\infty.
\end{equation*}
By \eqref{eq39}, we have
\[
B(x)\leq Q(x)\leq x^{1/5}\qquad(x\ \text{sufficiently large}).
\]
For $b\in B$, we have
\begin{align*}
b&\in Q\setminus F_0,\qquad
3b\notin3(Q\setminus\{b\}),\\
3(B\setminus\{b\})&\subseteq3(Q\setminus\{b\}),\qquad
3b\notin3(B\setminus\{b\}).
\end{align*}
This proves the first two assertions.

By \eqref{eq37} and \eqref{eq38}, we have
\begin{align*}
r_B(n)
&\geq r_Q(n)-\sum_{b\in F_0}r_Q(n;b)\\
&\geq r_Q(n)-C|F_0|\\
&\geq\frac{c_0}{2}(\log n)^3-C|F_0|\longrightarrow\infty
\qquad(n\longrightarrow\infty,\ n\equiv3\pmod4).
\end{align*}
Since $B\subseteq Q$, we also have
\begin{align*}
r_B(n)&\leq r_Q(n)\leq n^{1/2000}
\qquad(n\ \text{sufficiently large}),\\
r_B(n;b)&\leq r_Q(n;b)\leq C,\\
|S_B(m)\cap S_B(n)|&\leq|S_Q(m)\cap S_Q(n)|\leq D.
\end{align*}
Thus the next four assertions hold.

For every $b\in F_0$, we have
\[
|\{c\in Q:c\ne b,\ n-b-c\in E+E\}|\leq Q(n).
\]
By \eqref{eq38} and \eqref{eq39}, for sufficiently large $n\equiv2\pmod4$, we have
\begin{align*}
q_B(n)
&\geq q_Q(n)-|F_0|Q(n)\\
&\geq n^{5/16}-|F_0|n^{1/5}\\
&\geq\frac12n^{5/16}\geq n^{3/10}.
\end{align*}
This completes the proof of Lemma~\ref{lem12}.
\end{proof}

\begin{lemma}\label{lem13}
Let $B$ be the set in Lemma~\ref{lem12}, and let
\[
\delta=\frac1{100},\qquad \kappa=\frac1{20}.
\]
Let $G\subseteq B$ be finite, $B'=B\setminus G$, $a\in E\cup B'$ and $H\geq a$.
Then there exist arbitrarily large integers $m\equiv3\pmod4$ for which
a finite set $F\subseteq B'$ satisfies
\begin{align}
F&\subseteq S_B(m)\cap\bigl(\max\{H,m^\delta\},m\bigr],\quad |F|\leq r_B(m),\notag\\
m&\in4\bigl(E\cup(B'\setminus F)\bigr),\quad m\notin4\bigl((E\cup(B'\setminus F))\setminus\{a\}\bigr).\label{eq40}
\end{align}
\end{lemma}

\begin{proof}
For $m\equiv3\pmod4$, let
\[
\mathcal T_a(m)=
\bigl\{(b_1,b_2,b_3,e')\in\mathcal R_{B'}(m):
 a\notin\{b_1,b_2,b_3,e'\}\bigr\}.
\]

First, assume that $a\in B'$. Take a sufficiently large integer $t$, and let
\[
b_*=a,\qquad e_*=4t^2,\qquad
m=3a+4t^2,\qquad L=\max\{H,m^\delta\}.
\]
Since $\delta<1/2$, we have
\[
m\equiv3\pmod4,\qquad
\frac{3a+3L}{4t}\longrightarrow0\quad(t\longrightarrow\infty).
\]
Let $R=(b_1,b_2,b_3,e')\in\mathcal T_a(m)$. If $\max V(R)\leq L$, then
\[e'=3a+e_*-(b_1+b_2+b_3),\]
and so
\[|e'-e_*|\leq3a+b_1+b_2+b_3\leq3a+3L<4t.\]

If $e'=4s^2\ne4t^2$, then
\[
4t\leq4|s-t|(s+t)=|e'-e_*|<4t.
\]
Hence
\[
e'=e_*,\qquad
3a=b_1+b_2+b_3\in3(B'\setminus\{a\})
\subseteq3(B\setminus\{a\}),
\]
which contradicts $3a\notin3(B\setminus\{a\})$ in Lemma~\ref{lem12}. Therefore, we may take
\[
f_R=\max V(R)>L,\qquad
f_R\in V(R)\setminus\{b_*\}
\quad(R\in\mathcal T_a(m)).
\]

Next, assume that $a\in E$. Take a sufficiently large integer $X\equiv2\pmod4$, and let
\[
U=X^\kappa,\qquad \xi=\frac1{120}.
\]
For $d=1,2,3$, let
\begin{align*}
\mathcal D_d(X)
 &=\bigl\{b\in O\cap[\sqrt X,X]:
 db+a\in d(O\cap[1,U])+E\bigr\},\\
\mathcal D(X)&=\bigcup_{d=1}^3\mathcal D_d(X).
\end{align*}
Let $c_1,\ldots,c_d\in O\cap[1,U]$, and put
\[
v=a-\sum_{i=1}^d c_i.
\]
Then
\[
v\equiv-d\pmod4,\qquad
0<|v|\leq a+3U\ll_a X^\kappa.
\]
Write $b=x^2$ and $e'=y^2$, where $x$ is a nonnegative odd integer and $y$ is a nonnegative even integer. Since
\[
db+a=c_1+\cdots+c_d+e',
\]
we have

\[y^2-dx^2=v,\]
\[0\leq x^2=b\leq X,\quad 0\leq y^2=db+a-\sum_{i=1}^d c_i\leq3X+a,\]
and so
\[|x|,|y|\ll_a X^{1/2}.\]

For $d=2,3$, by Lemma~\ref{lem1}, we have
\[
\bigl|\{(x,y):y^2-dx^2=v,\ |x|,|y|\ll_a X^{1/2}\}\bigr|
\ll_{a,\xi}X^\xi.
\]
For $d=1$, we have
\begin{align*}
(y-x)(y+x)&=v\ne0,\\
\bigl|\{(x,y):y^2-x^2=v\}\bigr|
&\ll\tau(|v|)\ll_{a,\xi}X^\xi.
\end{align*}
Therefore,
\begin{align*}
|\mathcal D(X)|
&\leq\sum_{d=1}^3|\mathcal D_d(X)|\\
&\ll_a X^\xi\sum_{d=1}^3|O\cap[1,U]|^d\\
&\ll_a X^\xi\bigl(U^{1/2}+U+U^{3/2}\bigr)\\
&\ll_a X^{3\kappa/2+\xi}=X^{1/12}.
\end{align*}
By Lemma~\ref{lem12} and $X\equiv2\pmod4$, we have
\[X^{3/10}\leq q_B(X)\leq\binom{B(X)}2\leq\frac{B(X)^2}{2},\]
and so
\[B(X)\geq\sqrt2\,X^{3/20}.\]
Hence
\begin{align*}
|B'\cap[\sqrt X,X]|
&\geq B(X)-B(\sqrt X)-|G|\\
&\geq X^{3/20}-X^{1/10}-|G|
\geq\frac12X^{3/20}.
\end{align*}
Combining the above two estimates, we obtain
\[
\frac{|\mathcal D(X)|}{|B'\cap[\sqrt X,X]|}
\ll_a X^{1/12-3/20}=X^{-1/15}\longrightarrow0.
\]
Hence we may choose
\[
b_*\in(B'\cap[\sqrt X,X])\setminus\mathcal D(X),\qquad
e_*=a,\qquad m=a+3b_*.
\]
Since $\delta<\kappa<1/2$, for sufficiently large $X$, we have

\[m\equiv3\pmod4,\qquad 3\sqrt X\leq m\leq a+3X,\quad U<\sqrt X\leq b_*,\]
Then
\[\frac{U}{m^\delta}\geq\frac{X^\kappa}{(a+3X)^\delta}\longrightarrow\infty,\]
and so
\[U>L:=\max\{H,m^\delta\}.\]
Let $R=(b_1,b_2,b_3,e')\in\mathcal T_a(m)$, and let
\[
d=\bigl|\{i\in\{1,2,3\}:b_i\ne b_*\}\bigr|.
\]
Since $e'\ne a$ and $a+3b_*=b_1+b_2+b_3+e'$, we have $1\leq d\leq3$.
If $V(R)\setminus\{b_*\}\subseteq[1,U]$, then
\begin{align*}
db_*+a
&=\sum_{\substack{1\leq i\leq3\\b_i\ne b_*}}b_i+e'
\in d(O\cap[1,U])+E,
\end{align*}
and so
\[b_*\in\mathcal D_d(X)\subseteq\mathcal D(X),\]
which contradicts $b_*\notin\mathcal D(X)$. Hence we may take
\[
f_R=\max\bigl(V(R)\setminus\{b_*\}\bigr)>U>L
\quad(R\in\mathcal T_a(m)).
\]

In both cases, let
\[
F=\{f_R:R\in\mathcal T_a(m)\}.
\]
Then
\begin{align*}
F&\subseteq B'\cap S_B(m)\cap(L,m],\\
|F|&\leq|\mathcal T_a(m)|\leq r_{B'}(m)\leq r_B(m),\\
b_*&\in B'\setminus F,\qquad e_*\in E,
\end{align*}
and so
\[m=b_*+b_*+b_*+e_*\in4\bigl(E\cup(B'\setminus F)\bigr).\]

Moreover, since
\[
f_R\in V(R)\cap F\quad(R\in\mathcal T_a(m)),
\]
we have
\begin{align*}
&\bigl\{(b_1,b_2,b_3,e')\in\mathcal R_{B'\setminus F}(m):
 a\notin\{b_1,b_2,b_3,e'\}\bigr\}\\
=&\{R\in\mathcal T_a(m):V(R)\cap F=\varnothing\}
=\varnothing.
\end{align*}
Since $m\equiv3\pmod4$, it follows that
\[
m\notin4\bigl((E\cup(B'\setminus F))\setminus\{a\}\bigr).
\]
This completes the proof of Lemma~\ref{lem13}.
\end{proof}

\section{Proof of Theorem \ref{thm1}}

\begin{proof}[Proof of Theorem \ref{thm1}]
Let $B,C,D$ be as in Lemma~\ref{lem12}. We have
\begin{align*}
\{e\bmod16:e\in E\}&=\{0,4\},\\
\{e\bmod16:e\in E+E\}&=\{0,4,8\},\\
\{b\bmod16:b\in O\}&=\{1,9\}.
\end{align*}
Take a sufficiently large $n_*\equiv14\pmod{16}$. Since $q_B(n_*)>0$, we may choose
\[
b,c\in B,\quad b<c,\qquad
n_*-b-c\in E+E.
\]
Then
\[(b+c)\bmod16\in\{2,10\}\cap\{14,10,6\}=\{10\},\]
\[\{b\bmod16,c\bmod16\}=\{1,9\}.\]

Hence we may choose
\[
u,v\in B,\qquad u\equiv1\pmod{16},\qquad v\equiv9\pmod{16}.
\]
Let $A_0=E\cup B$. By the four-square theorem and the three-square theorem \cite{Grosswald}, we have
\[
4S=\N,\qquad
\N\setminus3S=\{4^\ell(8k+7):\ell,k\in\N\}=:Q.
\]
If $n\equiv0\pmod4$, choose $t_1,t_2,t_3,t_4\in\N$ such that
\[
\frac n4=t_1^2+t_2^2+t_3^2+t_4^2.
\]
Then
\[
n=4t_1^2+4t_2^2+4t_3^2+4t_4^2\in4E\subseteq4A_0.
\]
For $q,q'\in Q$, we have
\[
q\bmod4\in\{0,3\},\qquad
(q-q')\bmod4\in\{0,1,3\}.
\]
If $n\equiv1\pmod4$ and $n>\max\{u,v\}$, then
\[\frac{n-u}{4}-\frac{n-v}{4}=\frac{v-u}{4}\equiv2\pmod4,\]
It follows that
\[\left\{\frac{n-u}{4},\frac{n-v}{4}\right\}\not\subseteq Q,\]
and so
\[\left\{\frac{n-u}{4},\frac{n-v}{4}\right\}\cap3S\ne\varnothing.\]
Hence
\begin{equation}\label{eq41}
n\in\{u,v\}+E+E+E\subseteq4A_0.
\end{equation}
By Lemma~\ref{lem12}, for sufficiently large $n$, we also have
\begin{align*}
q_B(n)>0,\quad n\equiv2\pmod4:
&\qquad n\in B+B+E+E\subseteq4A_0,\\
r_B(n)>0,\quad n\equiv3\pmod4:
&\qquad n\in B+B+B+E\subseteq4A_0.
\end{align*}

Fix
\[
\delta=\frac1{100},\qquad
\eta=\frac1{2000}.
\]
Then
\[
\frac\eta\delta+\frac15
=\frac14<\frac3{10}.
\]
By Lemma~\ref{lem12}, we may fix an integer $N_0>\max\{u,v\}$ such that
\begin{align}
&[N_0,\infty)\cap\N\subseteq4A_0,\quad r_B(n)\leq n^\eta\qquad(n\geq N_0),\notag\\
B(n)\leq& n^{1/5}\qquad(n\geq N_0),\quad q_B(n)\geq n^{3/10}
\qquad(n\geq N_0,\ n\equiv2\pmod4).\label{eq42}
\end{align}

Define the sequence $(t_j)_{j\geq1}$ by
\begin{equation}\label{eq43}
t_{q(q+1)/2+r+1}=r^2
\qquad(q\in\N,\ 0\leq r\leq q).
\end{equation}
Let
\[
G_0=\varnothing,\qquad H_0=m_0=0,\qquad B_0=B.
\]
We shall construct finite sets $G_j\subseteq B$ and integers $H_j,m_j$ by induction. Let
\[
B_j=B\setminus G_j,\qquad A_j=E\cup B_j.
\]
We require that
\begin{equation}\label{eq44}
\{u,v\}\subseteq B_j,\qquad
[N_0,\infty)\cap\N\subseteq4A_j
\qquad(j\geq0).
\end{equation}
Since $u,v\in B_0$, it follows from \eqref{eq42} that \eqref{eq44} holds for $j=0$.

Assume that the construction has been completed up to $j-1$. Let $G=G_{j-1}$, and put
\[
a_j=\begin{cases}
t_j,&t_j\in A_{j-1},\\
0,&t_j\notin A_{j-1}.
\end{cases}
\]
Then $a_j\in A_{j-1}$. By \eqref{eq42}, for $n\equiv2\pmod4$, we have
\begin{align*}
\frac{(|G|+n^{\eta/\delta})B(n)}{q_B(n)}
&\leq |G|n^{-1/10}
       +n^{-1/10+\eta/\delta}\\
&=|G|n^{-1/10}+n^{-1/20}\longrightarrow0.
\end{align*}
Moreover, by Lemma~\ref{lem12}, we have
\[
r_B(n)\longrightarrow\infty
\qquad(n\longrightarrow\infty,\ n\equiv3\pmod4).
\]
Therefore, we may choose an integer $H_j$ such that
\begin{align}
H_j&>\max\{N_0,a_j,u,v,m_{j-1},H_{j-1}\},\notag\\
r_B(n)&>C(|G|+D)+1
\qquad(n\geq H_j,\ n\equiv3\pmod4),\notag\\
q_B(n)&>(|G|+n^{\eta/\delta})B(n)
\qquad(n\geq H_j,\ n\equiv2\pmod4).\label{eq45}
\end{align}
Applying Lemma~\ref{lem13} with $B'=B_{j-1}$, $a=a_j$ and $H=H_j$, we choose
\[
m_j>H_j,\qquad m_j\equiv3\pmod4,
\]
and the corresponding set $F_j$. Let
\[
G_j=G_{j-1}\cup F_j.
\]
By \eqref{eq40} and \eqref{eq42}, we have
\begin{align}
F_j&\subseteq B_{j-1}\cap S_B(m_j)
\cap\bigl(\max\{H_j,m_j^\delta\},m_j\bigr],\quad
|F_j|\leq r_B(m_j)\leq m_j^\eta.\label{eq46}
\end{align}
\[B_j=B_{j-1}\setminus F_j,\qquad
A_j=A_{j-1}\setminus F_j,\qquad
\{u,v\}\subseteq B_{j-1}\cap[0,H_j]\subseteq B_j.\]
By Lemma~\ref{lem13}, we also have
\begin{equation}\label{eq47}
m_j\in4A_j,\qquad m_j\notin4(A_j\setminus\{a_j\}).
\end{equation}

We now verify \eqref{eq44}. If $N_0\leq n<H_j$, then by \eqref{eq46}, we have
\[F_j\cap[0,n]=\varnothing,\quad A_j\cap[0,n]=A_{j-1}\cap[0,n],\]
\[n\in4(A_{j-1}\cap[0,n])=4(A_j\cap[0,n])\subseteq4A_j.\]
We may therefore assume that $n\geq H_j$. If $n\equiv3\pmod4$ and $n\ne m_j$, then by Lemma~\ref{lem12} and \eqref{eq46}, we have
\[|F_j\cap S_B(n)|\leq|S_B(m_j)\cap S_B(n)|\leq D,\]
\begin{align*}
r_{B_j}(n)
&\geq r_B(n)-\sum_{b\in(G\cup F_j)\cap S_B(n)}r_B(n;b)\\
&\geq r_B(n)-C|G|-C|F_j\cap S_B(n)|\\
&\geq r_B(n)-C(|G|+D)>0.
\end{align*}
Hence
\[
n\in B_j+B_j+B_j+E\subseteq4A_j.
\]
If $n=m_j$, then \eqref{eq47} also gives $n\in4A_j$. If $n\equiv2\pmod4$, then by \eqref{eq46}, we have
\begin{align*}
F_j\cap[0,n]&=\varnothing\qquad(n\leq m_j^\delta),\\
|F_j\cap[0,n]|&\leq |F_j|\leq m_j^\eta<n^{\eta/\delta}
\qquad(n>m_j^\delta).
\end{align*}
Therefore,
\begin{align*}
q_{B_j}(n)
&\geq q_B(n)
-\bigl(|G\cap[0,n]|+|F_j\cap[0,n]|\bigr)B(n)\\
&\geq q_B(n)-(|G|+n^{\eta/\delta})B(n)>0,\\
n&\in B_j+B_j+E+E\subseteq4A_j.
\end{align*}
If $n\equiv0\pmod4$, then
\[
n\in4E\subseteq4A_j.
\]
If $n\equiv1\pmod4$, then by \eqref{eq41} and $\{u,v\}\subseteq B_j$, we have
\[
n\in\{u,v\}+E+E+E\subseteq4A_j.
\]
Therefore, \eqref{eq44} holds for every $j\geq0$.

Let
\[
B_\infty=\bigcap_{j\geq0}B_j,\qquad
A=E\cup B_\infty=\bigcap_{j\geq0}A_j.
\]
Since $B_\infty\subseteq B\subseteq O$, we have
\[
A=E\cup B_\infty\subseteq E\cup O=S.
\]
By \eqref{eq45}, we have
\[
H_{j+1}>m_j>H_j,\qquad H_j\longrightarrow\infty.
\]
Fix $n\geq N_0$, and choose $j$ such that $H_j>n$. For every $i\geq j$, we have
\[F_i\subseteq(H_i,\infty)\subseteq(H_j,\infty),\]
and so
\[F_i\cap[0,n]=\varnothing.\]
Then
\[A\cap[0,n]=A_{j-1}\cap[0,n],\]
\[n\in4(A_{j-1}\cap[0,n])=4(A\cap[0,n])\subseteq4A.\]
Hence
\[
\N\setminus4A\subseteq[0,N_0),\qquad
|\N\setminus4A|<\infty.\]
Fix $a\in A$, and write $a=s^2$, where $s\in\N$. By \eqref{eq43}, the set
\[
I_a=\left\{\frac{q(q+1)}2+s+1:q\geq s\right\}
\]
satisfies
\[
|I_a|=\infty,\qquad
t_j=a\in A\subseteq A_{j-1},\qquad a_j=a
\quad(j\in I_a).
\]
For $j\in I_a$ and $i>j$, by \eqref{eq45} and \eqref{eq46}, we have
\[
F_i\subseteq(H_i,\infty)\subseteq(H_{j+1},\infty)
\subseteq(m_j,\infty).
\]
Combining this with \eqref{eq47}, we obtain
\[m_j\in4(A_j\cap[0,m_j])=4(A\cap[0,m_j])\subseteq4A,\quad m_j\notin4(A\setminus\{a\}).\]
Since $m_{j+1}>m_j$, we have
\[
|\N\setminus4(A\setminus\{a\})|
\geq|\{m_j:j\in I_a\}|=\infty.\]

Thus $A$ is a minimal asymptotic basis of order $4$. This completes the proof of Theorem~\ref{thm1}.
\end{proof}

\end{document}